\documentclass[11pt,reqno]{amsart}

\usepackage[T1]{fontenc}
\usepackage{textcomp}
\usepackage{mathrsfs}
\usepackage{amsmath}
\usepackage{amsfonts}
\usepackage{amssymb}

\def\subjclass#1{{\renewcommand{\thefootnote}{}%
\footnote{\emph{Mathematics Subject Classification (2020):} #1}}}

\usepackage{amsfonts}
\usepackage{amssymb}

\hoffset=- 2cm \voffset=- 0cm 
 \theoremstyle{plain}
\newtheorem{Thm}{Theorem}

\newtheorem{Prop}[Thm]{Proposition}

\newtheorem{Lem}[Thm]{Lemma}
\newtheorem{Cor}[Thm]{Corollary}

\usepackage{amssymb}
\usepackage{color}

\newcommand\dist{\operatorname{dist}}

\def\0{\mathbf 0}

\errorcontextlines=0 \numberwithin{equation}{section}
\numberwithin{Thm}{section}
\allowdisplaybreaks

\begin{document}
	
\title[Multi-bump solutions for the critical Choquard equation]{Multi-bump solutions for the critical Choquard equation with deepening potential well and logarithmic nonlinearity}

\author{Houzhi Tang}
\address{School of Mathematics and Statistics, Anqing Normal University, Anqing 246133, China}
\email{houzhitang@163.com}

\author{Ziqing Zhu$^*$}
\address{School of Mathematics and Statistics, Anqing Normal University, Anqing 246133, China}
\email{ziqingzhu1029@163.com}
	
\thanks{$^*$ Corresponding author}
	

\begin{abstract}
In this paper, we study the following Choquard equation with deepening potential well and logarithmic nonlinearity
$$
-\Delta u + \left( \lambda V(x) +1\right) u = \left(\dfrac{1}{|x|^\mu} * |u|^{2_{\mu}^*}\right)|u|^{2_{\mu}^*-2}u+\vartheta u\log u^2,\quad x\in\mathbb{R}^N,
$$
where $\lambda>0$ is a real parameter, $N \geq 4$, $0<\mu<4$, $\vartheta \in \left(0,+\infty\right)$, $\displaystyle 2_{\mu}^*=\frac{2N-\mu}{N-2}$, and the nonnegative function $V(x)\in C(\mathbb{R}^{N},\mathbb{R})$ has a deepening potential well.
We show that if the zero set of $V$ has several isolated connected components $\Omega_{1},\Omega_{2},...,\Omega_{k}$ such that the interior of $\Omega_{j}$ is non-empty and $\partial\Omega_{j}$ is smooth, then for $\lambda$ and $\vartheta$ large enough, the above equation has at least $2^{k}-1$ multi-bump solutions.
\end{abstract}
\maketitle

\section{Introduction and main results}
In this paper, we study the existence of multi-bump solutions of the following critical Choquard equation with deepening potential well and logarithmic nonlinearity
\begin{equation}\label{1.1}
-\Delta u + \left( \lambda V(x) +1\right) u = \left(\dfrac{1}{|x|^\mu} * |u|^{2_{\mu}^*}\right)|u|^{2_{\mu}^*-2}u+\vartheta u\log u^2,\quad x\in\mathbb{R}^N,
\end{equation}
where $\lambda>0$ is a real parameter, $N \geq 4$, $0<\mu<4$, $\vartheta \in \left(0,+\infty\right)$, $\displaystyle2_{\mu}^*=\frac{2N-\mu}{N-2}$ is the critical exponent in the sense of the Hardy-Littlewood-Sobolev inequality, and the nonnegative function $V(x)\in C(\mathbb{R}^{N},\mathbb{R})$ has a deepening
potential well.

The nonlinear Choquard equation
\begin{equation}\label{In1}
-\Delta u + V(x)u =\left(\frac{1}{|x|^\mu}*|u|^p\right)|u|^{p-2}u, \quad x\in \mathbb{R}^N,
\end{equation}
$p=2$ and $\mu=1$, goes back to the description of the quantum theory of a polaron at rest by Pekar in \cite{pekeris1935} and the modeling of an electron trapped in its own hole in the work of Choquard, as a certain approximation to Hartree-Fock theory of one‑component plasma \cite{lieb1977}. In some particular cases, this equation is also known as the Schr\"{o}dinger-Newton equation, which was introduced by Penrose in his discussion on the self-gravitational collapse of a quantum mechanical wave function \cite{perthame1980}. The existence and qualitative properties of solutions of problem \eqref{In1} have been widely studied in the last decades. We refer to \cite{{lieb1983}, {ma2010}, {moroz2013},{moroz2015existence},{T2024},{tangzhu2026existence},{tang2027multiplicity}} and the references therein.

In recent decades, a lot of mathematical efforts have been devoted to the study of the existence and multiplicity of solutions to the nonlinear Schr\"{o}dinger equation with deepening potential well
\begin{equation}\label{In2}
-\Delta u + \bigr(\lambda V(x) + Z(x)\bigr)u = f(u), \quad x \in \mathbb{R}^N,
\end{equation}
where $\lambda>0$ and the functions $V(x)$ and $Z(x)$ satisfy suitable assumptions. Ding and Tanaka \cite{ding2003multiplicity} investigated problem \eqref{In2} with $f(u) = u^p$, where $p \in \left(1, \frac{N+2}{N-2}\right)$ for $N \geq 3$ and $p \in (1, \infty)$ for $N = 1, 2$. They proved that problem \eqref{In2} admits at least $2^k - 1$ positive multi-bump solutions when $\lambda$ is sufficiently large.
In \cite{AlvesDeMoraisFilhoSouto2009}, Alves et al. studied the existence of positive multi-bump solutions for 
problem \eqref{In2} and $N\geq3$. For the case $N =2,$ when $f$ has exponential critical growth, Alves and 
Souto \cite{AlvesSouto2008} obtained the same results. For other related results, we refer the reader to \cite{{alves2006existence}, {GaoYang2017},{gao2018brezis},{gaoyang},{GuoTang2014},{Han2006},{shen2018critical}}.

If the nonlinear Choquard equation is equipped with deepening potential well of
the form $\lambda V(x)+1$ where $V(x)$ is a nonnegative continuous function such that $\Omega =
\text{int} (V^{-1}(0))$ has several isolated connected components $\Omega_{1},\Omega_{2},...,\Omega_{k}$ such that the interior of $\Omega_{j}$ is non-empty and $\partial\Omega_{j}$ is smooth.
In \cite{AlvesNobregaWang2016}, Alves et al. studied the existence of multi-bump solutions for the Choquard equation as follows
\begin{equation}\label{In3}
-\Delta u + (\lambda V(x)+1)u = \left(\frac{1}{|x|^\mu} * |u|^p\right)|u|^{p-2}u, \quad x\in\mathbb{R}^3,
\end{equation}
where $\mu\in(0,3)$, $p\in(2,6-\mu)$, the nonnegative continuous function $V(x)$ has a potential well. By variational methods, they proved that problem \eqref{In3} has at least $2^{k}-1$ multi-bump solutions with $\lambda$ large enough. 

We need to point out that most of the existing results for the nonlinear Choquard equation \eqref{In3} require that the exponent $p$ satisfies
$$
\frac{2N-\mu}{N} < p < \frac{2N-\mu}{N-2}.
$$
To understand why the range of $p$ makes sense, it is necessary to recall the well-known Hardy-Littlewood-Sobolev inequality.

\begin{Prop}\label{P2.1}$($\cite{EMA2001} Hardy-Littlewood-Sobolev inequality$)$
Let $s, r>1$ and $0<\mu<N$ with $1/s+\mu/N+1/r=2$.
Let $f\in L^{s}(\mathbb{R}^{N})$ and $h\in L^{r}(\mathbb{R}^{N})$, there exists a sharp constant $C(s, \mu, r, N)$ independent of $f$  and $ h$, such that
\begin{equation}\label{2.1}
\int_{\mathbb{R}^{N}} \int_{\mathbb{R}^{N}} \frac{f(x) h(y)}{|x-y|^{\mu}} dxdy \leq C(s, \mu, r, N)|f|_{s}|h|_{r}.
\end{equation}
\end{Prop}
\noindent If $\displaystyle s=r=\frac{2N}{2N-\mu}$, then there is equality in \eqref{2.1} if and only if $f\equiv Ch$ and
$$
h(x)=A(\gamma^2+|x-a|^2)^{-\frac{2N-\mu}{2}}
$$
for some $A\in\mathbb{C}$, $0\neq \gamma\in\mathbb{R}$ and $a\in\mathbb{R}^N$.
Notice that, by the Hardy-Littlewood-Sobolev inequality, the integral
$$
\int_{\mathbb{R}^N}\int_{\mathbb{R}^N}\frac{|u(x)|^p|u(y)|^p}{|x-y|^\mu}dxdy
$$
is well defined if $|u|^p\in L^s(\mathbb{R}^N)$ for some $s>1$ satisfying
$$
\frac{2}{s}+\frac{\mu}{N}=2.
$$
Thus, for $u\in H^1(\mathbb{R}^N)$, by the Sobolev embedding theorems, we know
$$
2\leq sp\leq \frac{2N}{N-2},
$$
that is
$$
\frac{2N-\mu}{N}\leq p\leq \frac{2N-\mu}{N-2}.
$$
Thus, $\displaystyle\frac{2N-\mu}{N}$ is called the lower critical exponent and $\displaystyle2^*_\mu=\frac{2N-\mu}{N-2}$ is the upper critical exponent in the sense of the Hardy-Littlewood-Sobolev inequality and the Laplace operator. In order to study the equation with upper critical exponent $2_\mu^*$, we will use $S_{H,L}$ to denote the best constant defined by
\begin{equation}\label{2.2}
S_{H,L}:= \inf_{u\in D^{1,2}(\mathbb{R}^N)\setminus\{0\}}
\frac{\displaystyle\int_{\mathbb{R}^N} |\nabla u|^2 dx}
{\displaystyle\left(\int_{\mathbb{R}^N}\int_{\mathbb{R}^N} \frac{|u(x)|^{2_\mu^*}|u(y)|^{2_\mu^*}}{|x-y|^\mu} dxdy\right)^{\frac{N-2}{2N-\mu}}},
\end{equation}
where $D^{1,2}(\mathbb{R}^N) = \bigl\{u\in L^{2^*}(\mathbb{R}^N,\mathbb C): \nabla u \in L^2(\mathbb{R}^N,\mathbb{C})\bigr\}$.

From the commentaries above, we can easily draw the following conclusion.

\begin{Lem}\label{L2.2} $($\cite{gao2018brezis}$)$
The constant $S_{H,L}$ defined in $\eqref{2.2}$ is achieved if and only if
$$
u = C\left(\frac{b}{b^2 + |x-a|^2}\right)^{\frac{N-2}{2}},
$$
where $C>0$ is a fixed constant, $a\in\mathbb{R}^N$ and $b\in(0,\infty)$ are parameters. Furthermore,
$$
S_{H,L} = \frac{S}{C(N,\mu)^{\frac{N-2}{2N-\mu}}},
$$
where $S$ is the best Sobolev constant.
\end{Lem}
\noindent If we consider the minimizer for $S$ given by $U(x):=\dfrac{[N(N-2)]^{\frac{N-2}{4}}}{\left(1+|x|^2\right)^{\frac{N-2}{2}}}$ (see \cite{willem1996minimax}), then
$$
\bar U(x) = S^{\frac{(N-\mu)(2-N)}{4(N+2-\mu)}} C(N,\mu)^{\frac{2-N}{2(N+2-\mu)}}U(x)
$$
is the unique minimizer for $S_{H,L}$ that satisfies
$$
-\Delta u = \left(\int_{\mathbb{R}^N} \frac{|u(y)|^{2_\mu^*}}{|x-y|^\mu}dy\right)|u|^{2_\mu^*-2}u \quad \text{ in } \mathbb{R}^N
$$
and
$$
\int_{\mathbb{R}^N} |\nabla \bar U|^2 dx
= \int_{\mathbb{R}^N}\int_{\mathbb{R}^N} \frac{|\bar U(x)|^{2_\mu^*}|\bar U(y)|^{2_\mu^*}}{|x-y|^\mu} dxdy
= S_{H,L}^{\frac{2N-\mu}{N+2-\mu}}.
$$
Moreover, for every open subset $\Omega$ of $\mathbb{R}^N$, it follows from Lemma $1.3$ in \cite{gao2018brezis} that
\begin{equation}\label{2.3}
S_{H,L}(\Omega):=\inf_{u\in D_0^{1,2}(\Omega)\setminus\{0\}}
\frac{\displaystyle\int_\Omega |\nabla u|^2 dx}
{\displaystyle\left(\int_\Omega\int_\Omega \frac{|u(x)|^{2^*_\mu}|u(y)|^{2^*_\mu}}{|x-y|^\mu}dxdy\right)^{\frac{N-2}{2N-\mu}}}=S_{H,L}.
\end{equation}
Here, $S_{H,L}(\Omega)$ is never achieved except $\Omega=\mathbb{R}^N$. 

For the critical case of problem \eqref{In3}, Shen et al. \cite{shen2018critical} studied the Choquard equation
$$
-\Delta u + \big(\lambda V(x) - \beta\big)u = \big(|x|^{-\mu} * |u|^{2^*_\mu}\big)|u|^{2^*_\mu - 2}u,\quad x \in \mathbb{R}^N.
$$
They proved the existence and multiplicity of solutions for sufficiently large $\lambda$, together with the localization of ground state solutions near the potential well.

On the other hand, multi-bump phenomena in deepening potential well have also been studied for logarithmic Schr\"{o}dinger equations. This class of equations plays an important role in many physical applications, such as quantum mechanics, quantum optics, nuclear physics, transport and diffusion phenomena, open quantum systems, and effective quantum gravity (see \cite{{AvdeenkovZloshchastiev2011},{BialynickiBirulaMycielski1976},{Hefther1985},{Laure2008},{Yasue1978},{Zloshchastiev2010}}). Such equations originated from the following form
$$
\begin{cases}
\partial_t v(t,x) = i\Delta v(t,x) + i\lambda v(t,x)\log\big(|v(t,x)|^2\big) + iW\big(t,x,|v|^2\big)v(t,x), & x\in\mathbb{R}^{N},\ t>0,\\
v(0,x) = v_0(x), & x\in\mathbb{R}^{N},
\end{cases}
$$
where $\Delta$ is the Laplacian operator on $\mathcal{K} \subset \mathbb{R}^{N}$, $\mathcal{K}$ is either a bounded domain with homogeneous Dirichlet boundary condition or $\mathbb{R}^{N}$, $t$ is time, $x$ is spatial coordinate, $\lambda \in \mathbb{R} \setminus \{0\}$ denotes the force of nonlinear interaction, and $W$ is a real-valued function. The logarithmic Schr\"{o}dinger equation was introduced by Mycielski and Bialynicki-Birula in \cite{BialynickiBirulaMycielski1976}. They proved the separability of non
interacting systems, i.e., for non interacting subsystems, the nonlinear term does not introduce correlation. Tanaka and Zhang \cite{TanakaZhang2017} studied the multi-bump solutions for the spatially periodic logarithmic Schr\"{o}dinger equation
\begin{equation}\label{In4}
\begin{cases}
-\Delta u + V(x)u = Q(x)u \log u^2,\quad u>0, \quad x\in\mathbb{R}^N,\\
u\in H^1(\mathbb R^N),
\end{cases}
\end{equation}
where $N\geq 1$ and $V(x)$ and $Q(x)$ are spatially $1$-periodic functions of class $C^1$. The authors took an approach using spatially $2L$-periodic problems ($L\gg 1$) and showed the existence of infinitely many multi-bump solutions of the problem \eqref{In4}  which are distinct under $\mathbb Z^N$-action. Later, Alves and Ji in \cite{AlvesJi2022} studied the existence of multi-bump positive solutions for the following Schr\"{o}dinger equation with logarithmic nonlinearity
$$
\begin{cases}
-\Delta u + \lambda V(x)u = u\log u^2, & x \in \mathbb{R}^N,\\
u\in H^1(\mathbb R^N).
\end{cases}
$$
They applied penalization methods and variational methods to obtain the existence and multiplicity of multi-bump positive solutions.  For further research on the Schr\"{o}dinger equation with logarithmic nonlinearity, we refer to \cite{{AlvesFilho2018},{FengTangZhang2024},{JiXing2022},{ShenSquassina2025},{sun2025multi},{WangYin2025}} and the references therein.

Motivated by \cite{{AlvesJi2022},{AlvesNobregaWang2016},{shen2018critical}}, we study the existence and multiplicity of multi-bump solutions for a critical Choquard equation with deepening potential well and logarithmic nonlinearity. The simultaneous presence of the two nonlinearities causes several difficulties. Due to the presence of the logarithmic term, the associated energy functional is not well defined as a $C^{1}$-functional on $H^{1}(\mathbb{R}^{N})$, so the standard critical point theory cannot be applied directly. Moreover, the critical Choquard term leads to a loss of compactness, which makes the variational analysis more delicate.
To overcome these difficulties, following the approach in \cite{{JiSzulkin2016},{SquassinaSzulkin2015}}, we decompose the logarithmic term into a smooth part and a convex part. Inspired by the penalization arguments in \cite{{AlvesJi2022},{delPinoFelmer1996}}, we introduce an auxiliary problem on the bounded ball $B_R(0)$. After establishing the Palais-Smale condition and suitable uniform estimates, we construct a special minimax level and use a deformation argument to obtain a critical point of the auxiliary functional. Finally, letting $R\to+\infty$, we recover a solution of the original problem and study its limiting behavior as $\lambda\to+\infty$.

Throughout this paper, we make the following assumptions on $V(x)$:
$$
\begin{aligned}
(V_{1})&~V(x)\in C\left(\mathbb{R}^{N}, \mathbb{R}\right) \text{  and  } V(x) \geq 0;\\
(V_{2})&~\text{the potential well }\Omega:= \text{int} V^{-1}(0) \text{ is a non-empty bounded open set with smooth boundary}\\& \partial \Omega \text{ and } \bar{\Omega}=V^{-1}(0);\\
(V_{3})&~\Omega \text{ consists of } k \text{ components satisfying } \Omega = \Omega_1 \cup \Omega_2 \cup \cdots \cup \Omega_k \text{ and } \overline{\Omega}_i \cap \overline{\Omega}_j = \emptyset \text{ for } i \neq j.
\end{aligned}
$$

The main result is stated as follows.

\begin{Thm}\label{T1.1}
Assume that $(V_{1})$-$(V_{3})$ hold. Then, for any non-empty subset $\Gamma$ of $ \{1,2, \cdots, k\},$ there exist $\vartheta^*>0$ and $\lambda^{*}=\lambda^*\left(\vartheta^*\right)>0$ such that for all $\vartheta\geq\vartheta^*$ and $\lambda \geq \lambda^{*}$, problem \eqref{1.1} has a nontrivial solution $u_\lambda$. Moreover, the family $\{u_\lambda\}_{\lambda\geq\lambda^*}$ has the following properties: for any sequence  $\lambda_{n} \rightarrow \infty$, we can extract a subsequence $\lambda_{n_{i}}$ such that $u_{\lambda_{n_{i}}}$ converges strongly in $H^{1}(\mathbb{R}^{N})$  to a function $u$ which satisfies $u(x)=0 $ for $x \notin \Omega_{\Gamma}$  and the restriction  $u|_{\Omega_{\Gamma}}$ is a least energy solution of
\begin{equation}\label{1107}
\begin{cases}
-\Delta u + u = \left(\displaystyle\int_{\Omega_{\Gamma}}\dfrac{|u(y)|^{2_{\mu}^*}}{|x-y|^\mu} dy\right)|u|^{2_{\mu}^*-2}u+\vartheta u\log u^2, & x\in\Omega_\Gamma,\\
u = 0, & x\in\partial\Omega_\Gamma,
\end{cases}
\end{equation}
where $\Omega_{\Gamma}=\bigcup\limits_{j \in \Gamma} \Omega_{j}.$
\end{Thm}

The following corollary is a direct consequence of Theorem \ref{T1.1}.

\begin{Cor}\label{C1.2}
Under the assumptions of Theorem $\ref{T1.1}$, there exist $\vartheta^*>0$ and $\lambda^{*}=\lambda^*\left(\vartheta^*\right)>0$ such that for all $\vartheta\geq\vartheta^*$ and $\lambda \geq \lambda^*$, problem \eqref{1.1} has at least $2^k - 1$ nontrivial solutions.
\end{Cor}

This paper is organized as follows. In Section $2$, we give some preliminary results. In Section $3$, we study an auxiliary problem on the bounded ball $B_R(0)$. In Section $4$, we establish compactness results and uniform estimates. In Section $5$, we study the least energy levels $c_\Gamma$ and $c_{\lambda,\Gamma}$ and construct the admissible path class for the minimax argument. In Section $6$, we obtain a special solution of the auxiliary problem. Finally, in Section $7$, we complete the proof of Theorem \ref{T1.1}.

\section{Preliminary results}
In this section, we outline the variational framework for problem \eqref{1.1} and give some useful preliminary lemmas.
Recall that the Sobolev space $H^1 (\mathbb{R}^N)$ is defined by
$$
H^1 (\mathbb{R}^N)=\{u\in L^2(\mathbb{R}^N):|\nabla u|\in L^2(\mathbb{R}^N)\}.
$$
For each $\lambda>0$, let us denote by
$$
E_\lambda = \left\{ u \in H^1(\mathbb{R}^N): \int_{\mathbb{R}^N} V(x)|u|^2 dx < +\infty \right\}
$$
endowed with the norm
$$
\|u\|_\lambda = \left( \int_{\mathbb{R}^N} \left(|\nabla u|^2 + (\lambda V(x)+1)|u|^2\right) dx \right)^{\frac{1}{2}}.
$$
Since $V(x) \geq 0$ for all $x\in \mathbb{R}^N$, the embedding $E_\lambda \hookrightarrow H^1(\mathbb{R}^N)$ is continuous, so the embedding $E_\lambda \hookrightarrow L^q(\mathbb{R}^N)$ is also continuous for all $q\in [2,2^*]$.

For an open set $B_R(0)\subset\mathbb{R}^N$, we consider
$$
H_0^1(B_R(0)):=\{u\in L^2(B_R(0)): |\nabla u|\in L^2(B_R(0)), u|_{\partial B_R(0)} = 0
\}
$$
and denote by $E_{\lambda,R}$ the space $H_0^1(B_R(0))$ endowed with the norm 
$$
\|u\|_{\lambda,R} = \left(\int_{B_R(0)} \big(|\nabla u|^2 + (\lambda V(x)+1)|u|^2\big)dx\right)^{\frac{1}{2}}.
$$
The energy functional corresponding to problem \eqref{1.1} is defined by
$$
I_{\lambda}(u)= \frac{1}{2}\int_{\mathbb R^N} \left(|\nabla u|^2 + (\lambda V(x)+1)|u|^2\right) dx -\frac{1}{2\cdot 2_{\mu}^*} \int_{\mathbb{R}^N} \left( \frac{1}{|x|^\mu} * |u|^{2_{\mu}^*} \right) |u|^{2_{\mu}^*} dx - \vartheta\int_{\mathbb{R}^N} H(u) dx,
$$
where
$$
H(u) = \int_{0}^{u} t\log t^2 dt = \frac{1}{2} u^2 \log u^2 - \frac{u^2}{2}.
$$
Following the approach developed in \cite{JiSzulkin2016,SquassinaSzulkin2015}, for a small $\delta>0$, we define the following functions
$$
F_1(s)=
\begin{cases}
0, & s=0,\\[4pt]
-\dfrac{1}{2} s^2 \log s^2, & 0< |s| <\delta,\\[4pt]
-\dfrac{1}{2} s^2(\log \delta^2 + 3)+2\delta |s|-\dfrac{1}{2}\delta^2, & |s|\geq \delta
\end{cases}
$$
and
$$
F_2(s)=
\begin{cases}
0, & |s|<\delta,\\[4pt]
\dfrac{1}{2} s^2 \log\left(\dfrac{s^2}{\delta^2}\right)+2\delta |s|-\dfrac{3}{2} s^2-\dfrac{1}{2}\delta^2, & |s|\geq \delta.
\end{cases}
$$
Therefore, we obtain
\begin{equation}\label{2.4}
F_2(s)-F_1(s)=\frac{1}{2} s^2\log s^2,\quad \forall s\in\mathbb{R}.
\end{equation}
\noindent From \cite{JiSzulkin2016,SquassinaSzulkin2015}, $F_1$ and $F_2$ have the following properties:\\
$(f_1)$~for $0 < \delta < \delta_0$ sufficiently small, $F_1\in C^1(\mathbb{R},\mathbb{R})$ is an even and convex function with
$$
F_1'(s)s \geq 0 \quad \text{ and } \quad F_1 \geq 0;
$$
$(f_2)$~$F_2\in C^1(\mathbb{R},\mathbb{R})\cap C^2((\delta,+\infty),\mathbb{R}),$ and there exists $C>0$ such that
$$
|F_2'(s)| \leq C|s|^{q-1},\quad \forall \ 2<q<2^*:=\frac{2N}{N-2};
$$
$(f_3)$~the function $s \mapsto \dfrac{F_2'(s)}{s}$ is nondecreasing for $s > 0$, and is strictly increasing for $s > \delta;$\\
$(f_4)$~$\displaystyle \lim_{s\to\infty} \frac{F_2'(s)}{s} = \infty.$\\

\noindent For any $2<q<2^*$, it follows from $(f_2)$ that
\begin{equation}\label{2.5}
s^2 \log s^2 \leq C s^q,\quad \forall \ s \geq 0.
\end{equation}
The energy functional $I_{\lambda}$ can be rewritten as
$$
\begin{aligned}
I_{\lambda}(u) &=\frac{1}{2}\int_{\mathbb{R}^N} \left(|\nabla u|^2 + (\lambda V(x)+1+\vartheta)|u|^2\right) dx -\frac{1}{2\cdot{2_{\mu}^*}} \int_{\mathbb{R}^N} \left( \frac{1}{|x|^\mu} * |u|^{2_{\mu}^*} \right) |u|^{2_{\mu}^*} dx\\
&\quad +\vartheta \int_{\mathbb{R}^N} F_1(u)dx- \vartheta \int_{\mathbb{R}^N} F_2(u)dx.
\end{aligned}
$$
Hence, $I_{\lambda}$ can be decomposed as a sum of a $C^1$-functional with a convex and lower semicontinuous functional. Moreover, the critical points of $I_{\lambda}$ are the weak solutions of problem \eqref{1.1}.

By $(V_1)$, for any open set $K \subset \mathbb{R}^N$, we have
$$
\|u\|_{2,K}^2 \leq \int_K \left( |\nabla u|^2 + (\lambda V(x) + 1)|u|^2 \right) dx=\|u\|_{\lambda, K}^{2}, \quad \forall \ u\in E_{\lambda}(K) \text{ and } \lambda >0,
$$
where $\||u|\|_{2,K}^2 =\displaystyle \int_K |u|^2 dx$. This immediately implies the following property.

\begin{Lem}\label{L2.3}
There exist $a_0, b_0>0$ with $a_0\sim 1$ and $b_0\sim 0$ such that for any open set $K\subset\mathbb{R}^N$,
$$
a_0 \|u\|_{\lambda,K}^2 \leq \|u\|_{\lambda,K}^2 - b_0 \|u\|_{2,K}^2, \quad \forall \ u \in E_\lambda(K) \text{ and } \lambda >0.
$$
\end{Lem}

To prove the (PS) condition, we need a key lemma which is inspired by the Br{\'e}zis-Lieb convergence lemma \cite{brezis1983relation} and \cite[Lemma 2.2]{gao2018brezis}.

\begin{Lem}\label{L2.4}
Let $\{u_n\}$ be a bounded sequence in $L^{\frac{2N}{N-2}}(\mathbb{R}^N)$ such that $u_n \to u$ a.e. in $\mathbb{R}^N$. Then as $n\to\infty$, the following holds:
$$
\int_{\mathbb{R}^N} \big(|x|^{-\mu} * |u_n|^{2_\mu^*}\big)|u_n|^{2_\mu^*} dx -\int_{\mathbb{R}^N} \big(|x|^{-\mu} * |u_n-u|^{2_\mu^*}\big)|u_n-u|^{2_\mu^*} dx \to \int_{\mathbb{R}^N} \big(|x|^{-\mu} * |u|^{2_\mu^*}\big)|u|^{2_\mu^*} dx.
$$
\end{Lem}

\section{An auxiliary problem on the ball $B_R(0)$}
For each $j\in\{1,\dots,k\}$, we fix a bounded open subset $\Omega_j'$ with smooth boundary such that
$$
\overline{\Omega_j}\subset \Omega_j'
\qquad\text{and}\qquad
\overline{\Omega_j'}\cap \overline{\Omega_i'}=\emptyset \ \text{ for all } j\neq i.
$$
From now on, we fix a non-empty subset $\Gamma\subset\{1,\dots,k\}$ and $R>0$ such that $\Omega_\Gamma'\subset B_R(0)$ and
$$
\Omega_\Gamma=\bigcup_{j\in\Gamma}\Omega_j,\qquad
\Omega_\Gamma'=\bigcup_{j\in\Gamma}\Omega_j'.
$$
Let
$$
f(t) := t^{({2_{\mu}^*}-2)/2}, \quad F(t) := \int_0^t f(s)ds = \frac{2}{2_{\mu}^*} t^{{2_{\mu}^*}/2}, \quad t \geq 0.
$$
Then problem \eqref{1.1} can be equivalently written as
$$
-\Delta u + \big(\lambda V(x) + 1\big)u = \frac{2_{\mu}^*}{2}\left(\frac{1}{|x|^\mu} * F(|u|^2)\right) f(|u|^2) u + \vartheta u\log u^2, \quad x\in\mathbb{R}^N.
$$ 
Choose $\nu > 0$ satisfying
$\nu^{{({2_{\mu}^*}-2)}/{2}} = b_0$, where $b_0$ is given in Lemma $\ref{L2.3}$. Moreover, we set $\tilde{f},\widetilde{F}:\mathbb R\to\mathbb{R}$ given by
$$
\widetilde{f}(t) :=
\begin{cases}
0, & t \leq 0,\\
t^{{({2_{\mu}^*}-2)}/{2}}, & 0 \leq t \leq \nu, \\
b_0, & t \geq \nu
\end{cases}
$$
and $\widetilde{F}(t)=\displaystyle\int_0^t \tilde{f}(s)ds$. We also define
\begin{equation}\label{3.1}
g_1(x,t) := \chi_\Gamma(x)t^{{({2_{\mu}^*}-2)}/{2}}+ \left(1-\chi_\Gamma(x)\right)\widetilde{f}(t),
\end{equation}
where
\begin{equation}\label{3.2}
\chi_\Gamma(x)=
\begin{cases}
1, & x\in\Omega_\Gamma',\\
0, & x\in B_R(0)\setminus\Omega_\Gamma'
\end{cases}
\quad\text{and}\quad
G_1(x,t)=\int_0^t g_1(x,s)ds.
\end{equation}
From \eqref{3.1} and \eqref{3.2}, we can check that $g_1(x,t)$ is a Carath\'{e}odory function satisfying the following properties:
$$
\begin{aligned}
(g_1)&~g_1(x,t)=0 \text{ for each } t\leq 0;\\
(g_2)&~\lim_{t\to 0^+} g_1(x,t)=0 \text{ uniformly in } x\in B_{R}(0);\\
(g_3)&~g_1(x,t)\leq t^{({2_{\mu}^*}-2)/2} \text{ for all } t\geq 0;\\
(g_4)&~0\leq G_1(x,t)\leq g_1(x,t)t, \text{ for each } x\in\Omega'_\Gamma, t>0;\\
(g_5)&~0\leq G_1(x,t)\leq g_1(x,t)t\leq b_0 t, \text{ for each } x\in B_{R}(0)\setminus\Omega'_\Gamma, t>0;\\
(g_6)&~\text{for each } x\in\Omega'_\Gamma, \text{ the function } t\mapsto g_1(x,t) \text{ is strictly increasing in } t\in(0,+\infty) \text{ and for each } \\
&~x\in B_{R}(0)\setminus\Omega'_\Gamma, \text{ the function } t\mapsto g_1(x,t) \text{ is strictly increasing in } (0,\nu).
\end{aligned}
$$

\noindent Choose $\ell \in (0,1)$ sufficiently small and let $a > \delta$ satisfy $\dfrac{\vartheta F_2'(a)}{a} = \ell$. Let us define
$$
\tilde{F}_2'(t)=
\begin{cases}
\vartheta F_2'(t), & |t|\leq a,\\
\ell t, & |t|> a
\end{cases}
$$
and
$$
g_2(x,t)=\chi_\Gamma(x)\vartheta F_2'(t)+(1-\chi_\Gamma(x))\tilde{F}_2'(t).
$$
Now we consider the following auxiliary problem
\begin{equation}\label{3.3}
	\begin{cases}
\begin{aligned}
&-\Delta u  + \left(\lambda V(x)+1+\vartheta\right)u\\
&\qquad\qquad= \dfrac{2_{\mu}^*}{2}\left(\dfrac{1}{|x|^\mu} * G_1(x,|u|^2)\right) g_1(x,|u|^2)u+g_2(x,u) - \vartheta F_1'(u), &x \in B_R(0),\\
&\noindent u = 0, &x \in\partial B_R(0).
\end{aligned}
\end{cases}
\end{equation}
Set $\alpha=\min\{a,\sqrt{\nu}\}.$ It is worth mentioning that, if $u_{\lambda,R}$ is a solution of problem \eqref{3.3} with 
$$
|u_{\lambda,R}(x)| \leq \alpha \quad \text{ for a.e. } x \in B_R(0)\setminus \Omega_\Gamma',
$$ 
then $u_{\lambda,R}$ is also a solution of the following problem
\begin{equation}\label{3.4}
\begin{cases}
-\Delta u  + \left(\lambda V(x)+1\right) u = \dfrac{2_{\mu}^*}{2}\left(\dfrac{1}{|x|^\mu} * F(|u|^2)\right)f(|u|^2)u + \vartheta u\log u^2, &x \in B_R(0),\\
u = 0, &x \in\partial B_R(0).
\end{cases}
\end{equation}
Therefore, our goal is to find the nontrivial critical points for the energy functional
$$
\begin{aligned}
\Phi_{\lambda,R}(u) &= \frac{1}{2} \int_{B_{R}(0)} \big(|\nabla u|^2 + (\lambda V(x)+1+\vartheta)|u|^2\big) dx + \vartheta\int_{B_{R}(0)} F_1(u) dx - \int_{B_{R}(0)} G_2(x,u) dx\\
&\quad - \frac{2_{\mu}^*}{8} \int_{B_{R}(0)} \left( \frac{1}{|x|^\mu} * G_1(x,|u|^2) \right) G_1(x,|u|^2) dx,
\end{aligned}
$$
where $G_2(x,t)=\displaystyle\int_0^t g_2(x,s)ds.$ It is standard to prove that $\Phi_{\lambda,R} \in C^1(E_{\lambda,R},\mathbb{R})$.

\begin{Lem}\label{L3.1}
For all $u \in E_{\lambda,R}\setminus\{0\}$, there holds
$$
\int_{B_R(0)} \left( \frac{1}{|x|^\mu} * G_1(x,|u|^2) \right) g_1(x,|u|^2)|u|^2 dx
- \int_{B_R(0)} \left( \frac{1}{|x|^\mu} * G_1(x,|u|^2) \right) G_1(x,|u|^2) dx
\geq 0.
$$
\end{Lem}

\begin{proof}
From $(g_4)$ and $(g_5)$, the conclusion follows directly.
\end{proof}

Next, we prove that the functional $\Phi_{\lambda,R}$ satisfies the mountain pass geometry \cite{willem1996minimax}.

\begin{Lem}\label{L3.2}
For each fixed $\lambda>0$ and $R>0$ large enough, the functional $\Phi_{\lambda,R}$ satisfies the following properties:
\\$(i)$~there exist $\beta, r>0$ such that $\Phi_{\lambda,R}(u) \geq \beta$ if $\|u\|_{\lambda,R}=r;$
\\$(ii)$~there exists $e \in E_{\lambda,R}$ with $\|e\|_{\lambda,R}>r$ such that $\Phi_{\lambda,R}(e)<0.$
\end{Lem}

\begin{proof}
$(i)$~By the definitions of $G_2$ and $F_1$, we have
$$
0\leq G_2(x,t) \leq \vartheta F_2(t) \quad \text{and} \quad F_1(t) \geq 0.
$$
For $q\in (2,2^*)$, by $(f_2)$, the Sobolev embedding theorem, and the Hardy-Littlewood-Sobolev inequality, we obtain
$$
\begin{aligned}
\Phi_{\lambda,R}(u) &\geq \frac{1}{2} \|u\|_{\lambda,R}^2 - C\int_{B_{R}(0)}\vartheta |u|^q dx - C\int_{B_{R}(0)}\int_{B_{R}(0)} \frac{|u(x)|^{2_{\mu}^*}|u(y)|^{2_{\mu}^*}}{|x-y|^\mu} dxdy \\
&\geq \frac{1}{2} \|u\|_{\lambda,R}^2 - C \vartheta \|u\|_{\lambda,R}^q - C\|u\|_{\lambda,R}^{2\cdot{2_{\mu}^*}}.
\end{aligned}
$$
Since $q>2$ and $2\cdot{2_{\mu}^*}>2$, there exist $r,\beta>0$ such that
$\Phi_{\lambda,R}(u) \geq \beta$
if $\|u\|_{\lambda,R}=r$.\\
$(ii)$~Choose $v\in C_c^\infty(\Omega_\Gamma)$ such that $v\geq 0$ and $v\not\equiv 0$. Since $V = 0$ in $\Omega_\Gamma$, we have
$$
\begin{aligned}
\Phi_{\lambda,R}(tv) &= \frac{t^2}{2}\int_{\Omega_\Gamma} \big(|\nabla v|^2 + (1+\vartheta)|v|^2\big) dx - \frac{t^{2\cdot{2_{\mu}^*}}}{2\cdot{2_{\mu}^*}} \int_{\Omega_\Gamma}\int_{\Omega_\Gamma} \frac{|v(x)|^{2_{\mu}^*} |v(y)|^{2_{\mu}^*}}{|x-y|^\mu} dxdy \\
&\quad - \frac{\vartheta t^2}{2} \int_{\Omega_\Gamma} v^2 \log\big(t^2 v^2\big) dx\\
&\leq C t^2 - \frac{\vartheta t^2\log t^2}{2}\int_{\Omega_\Gamma} v^2 dx \to -\infty \quad \text{ as }
t \to +\infty.
\end{aligned}
$$
Hence, for $t_0>0$ large enough, $e = t_0 v$ satisfies $\|e\|_{\lambda,R} > r$ and $\Phi_{\lambda,R}(e) < 0.$
Thus, $(ii)$ holds.
\end{proof}

The mountain pass level associated with $\Phi_{\lambda,R}$, denoted by $c_{\lambda,R}$, is given by
$$
c_{\lambda,R} = \inf_{\gamma\in\Gamma_{\lambda,R}} \max_{t\in[0,1]} \Phi_{\lambda,R}(\gamma(t)),
$$
where $\Gamma_{\lambda,R} = \{\gamma \in C([0,1],E_{\lambda,R}): \gamma(0)=0 \text{ and } \Phi_{\lambda,R}(\gamma(1))<0\}$. By Lemma \ref{L3.2}, there exists $\beta>0$ such that
$$
c_{\lambda,R} \geq \beta,\quad \forall \ \lambda>0, \ R>0 \text{ large enough}.
$$

\begin{Lem}\label{L3.6}
For each fixed $\lambda > 0$ and $R > 0$ large enough, the mountain pass level $c_{\lambda,R}$ satisfies
$$
0 < c_{\lambda,R} < c^* := \frac{N+2-\mu}{4N-2\mu} S_{H,L}^{\frac{2N-\mu}{N+2-\mu}}.
$$
\end{Lem}

\begin{proof}
Fix $x_0 \in \Omega_\Gamma$ and choose $\rho > 0$ such that $B_{2\rho}(x_0) \subset \Omega_\Gamma$. Let $\eta_0 \in C^\infty([0,+\infty))$ satisfy
$$
0 \leq \eta_0 \leq 1,\qquad \eta_0 = 1 \text{ on } [0,1],\qquad \eta_0 = 0 \text{ on } [2,+\infty).
$$
Let $\bar{U}$ be the minimizer for $S_{H,L}$ given in Lemma \ref{L2.2}. For $\varepsilon>0$, we define
$$
\bar U_\varepsilon(x) = \varepsilon^{\frac{2-N}{2}} \bar U\left(\frac{x-x_0}{\varepsilon}\right), \quad
u_\varepsilon(x) = \eta_0\left(\frac{|x-x_0|}{\rho}\right) \bar U_\varepsilon(x).
$$
Thus, $u_\varepsilon \in C_0^\infty(\Omega_\Gamma) \subset E_{\lambda,R}$.
By \cite[Lemma 1.46]{willem1996minimax} and Lemma \ref{L2.2}, we know that
$$
\int_{\mathbb{R}^N} |\nabla \bar U_\varepsilon|^2 dx = \int_{\mathbb{R}^N}\int_{\mathbb{R}^N}
\frac{|\bar U_\varepsilon(x)|^{2_\mu^*}|\bar U_\varepsilon(y)|^{2_\mu^*}}{|x-y|^\mu} dxdy = S_{H,L}^{\frac{2N-\mu}{N+2-\mu}}
$$
as $\varepsilon \to 0^+$. Hence, we have
\begin{equation}\label{3.19}
\int_{\Omega_\Gamma} |\nabla u_\varepsilon|^2 dx = S_{H,L}^{\frac{2N-\mu}{N+2-\mu}} + O(\varepsilon^{N-2})
\end{equation}
and
\begin{equation}\label{3.20}
\left(\int_{\Omega_\Gamma}\int_{\Omega_\Gamma} \frac{|u_\varepsilon(x)|^{2^*_\mu}|u_\varepsilon(y)|^{2^*_\mu}}{|x-y|^\mu} dx dy\right)^{\frac{N-2}{2N-\mu}}
= S_{H,L}^{\frac{N-2}{N+2-\mu}} + O(\varepsilon^{N-2}).
\end{equation}
Since
$\operatorname{supp} u_\varepsilon \subset \Omega_\Gamma$, by \eqref{2.4} and the definition of $G_1$, for every $t>0$, we have
\begin{equation}\label{3.21}
\begin{aligned}
\Phi_{\lambda,R}(t u_\varepsilon)
&=\frac{t^2}{2}\int_{\Omega_\Gamma}|\nabla u_\varepsilon|^2 dx + \frac{\left(1+\vartheta\right)t^2}{2}\int_{\Omega_\Gamma} u_\varepsilon^2 dx -\frac{\vartheta t^2}{2}\int_{\Omega_\Gamma} u_\varepsilon^2\log(t^2 u_\varepsilon^2) dx \\
&\quad -\frac{t^{2\cdot 2^*_\mu}}{2\cdot 2^*_\mu}\int_{\Omega_\Gamma}\int_{\Omega_\Gamma} \frac{|u_\varepsilon(x)|^{2^*_\mu}|u_\varepsilon(y)|^{2^*_\mu}}{|x-y|^\mu}dx dy.
\end{aligned}
\end{equation}
By Lemma \ref{L3.2}, there exists $t_0>0$ such that
$$
\Phi_{\lambda,R}(t_0 u_\varepsilon) = \max_{t\geq 0} \Phi_{\lambda,R}(t u_\varepsilon).
$$
For $N\geq 5$, by Lemma \ref{L2.2}, there exists a fixed constant $A > 0$ such that
$$
\bar{U}_\varepsilon(x) = 
\frac{A \varepsilon^{\frac{N-2}{2}}}{\big(\varepsilon^2 + |x - x_0|^2\big)^{\frac{N-2}{2}}}.
$$
Set $r=|x-x_0|$, and we obtain
$$
\int_{\Omega_\Gamma} u_\varepsilon^2 dx
= A^2 |\mathbb{S}^{N-1}| \varepsilon^{N-2} \int_{0}^{2\rho} \eta_0^2\left(\frac{r}{\rho}\right) \frac{r^{N-1}}{(\varepsilon^2 + r^2)^{N-2}} dr,
$$
where $|\mathbb{S}^{N-1}|$ denotes the surface measure of the unit sphere in $\mathbb{R}^N$.
Since 
$$
\frac{s^{N-1}}{(1+s^2)^{N-2}} \sim s^{3-N}
$$
as $s \to +\infty$ for $N \geq 5$, we have
\begin{equation}\label{21:45}
\int_{\Omega_\Gamma} u_\varepsilon^2 dx = C \varepsilon^2 + O(\varepsilon^{N-2}).
\end{equation}
Notice that $u_\varepsilon = \bar{U}_\varepsilon$ on $0 \leq r \leq \rho$ and $0 \leq u_\varepsilon^2 \leq \bar{U}_\varepsilon^2 < e^{-1}$ on $\rho \leq r \leq 2\rho$, we obtain
$$
u_\varepsilon^2 \log u_\varepsilon^2 \geq \bar{U}_\varepsilon^2 \log \bar{U}_\varepsilon^2 \quad \text{ on } B_{2\rho}(x_0).
$$
Thus, we deduce that
$$
\begin{aligned}
\int_{\Omega_\Gamma} u_\varepsilon^2 \log u_\varepsilon^2 dx 
&\geq\int_{B_{2\rho}(x_0)} \bar{U}_\varepsilon^2 \log \bar{U}_\varepsilon^2 dx\\
&= A^2 |\mathbb{S}^{N-1}| \varepsilon^2 \int_{0}^{2\rho/\varepsilon} \frac{s^{N-1}}{(1+s^2)^{N-2}} \left(\log A^2 - (N-2)\left(\log\varepsilon+\log(1+s^2)\right)\right) ds.
\end{aligned}
$$ 
Consequently, we obtain
\begin{equation}\label{21:46}
\int_{\Omega_\Gamma} u_\varepsilon^2 \log u_\varepsilon^2 dx \geq C \varepsilon^2 |\log\varepsilon| - C \varepsilon^2.
\end{equation}
For $N=4$, by Lemma \ref{L2.2}, there exists a fixed constant $A_0 > 0$ such that
$$
\bar{U}_\varepsilon(x) = \frac{A_0\varepsilon}{\varepsilon^2 + |x - x_0|^2}.
$$
Arguing similarly, we have
\begin{equation}\label{3.24}
\int_{\Omega_\Gamma} u_\varepsilon^2 dx =|\mathbb{S}^3| A_0^2 \varepsilon^2 \int_{0}^{2\rho} \eta_0^2\left(\frac{r}{\rho}\right) \frac{r^3}{(\varepsilon^2 + r^2)^2} dr= |\mathbb{S}^3| A_0^2 \varepsilon^2 |\log\varepsilon| + O(\varepsilon^2)
\end{equation}
and
\begin{equation}\label{3.25}
\int_{\Omega_\Gamma} u_\varepsilon^2 \log u_\varepsilon^2 dx \geq |\mathbb{S}^3| A_0^2 \big(\log A_0^2 - 2\log(2\rho) - 1\big)\varepsilon^2 |\log\varepsilon| - C \varepsilon^2.
\end{equation}
Since
$\log A_0^2 - 2\log(2\rho) - 1 \to +\infty$ as $\rho \to 0^+,$
we may choose $\rho > 0$ sufficiently small satisfying
$$
\vartheta\left(\log A_0^2 - 2\log(2\rho) - 1\right) > 1+\vartheta.
$$
In particular, for all $N\geq4$, \eqref{21:45}-\eqref{3.25} imply that
\begin{equation}\label{15:06}
\int_{\Omega_\Gamma} u_\varepsilon^2 dx
=
\begin{cases}
C \varepsilon^2 + O(\varepsilon^{N-2}), & N\geq 5,\\[6pt]
C \varepsilon^2 |\log\varepsilon| + O(\varepsilon^2), & N=4
\end{cases}
\end{equation}
and
\begin{equation}\label{1121.1}
\int_{\Omega_\Gamma} u_\varepsilon^2 \log u_\varepsilon^2 dx
\geq
C \varepsilon^2 |\log\varepsilon| + O(\varepsilon^2).
\end{equation}
Differentiating \eqref{3.21} at $t=t_0$, we obtain
$$
\begin{aligned}
&\int_{\Omega_\Gamma} |\nabla u_\varepsilon|^2 dx
+ \int_{\Omega_\Gamma} u_\varepsilon^2 dx
- \vartheta \int_{\Omega_\Gamma} u_\varepsilon^2\log u_\varepsilon^2dx- \vartheta\big(\log t_0^2\big)\int_{\Omega_\Gamma} u_\varepsilon^2dx\\
&=t_0^{2\cdot 2_\mu^*-2}
\int_{\Omega_\Gamma}\int_{\Omega_\Gamma}
\frac{|u_\varepsilon(x)|^{2_\mu^*}|u_\varepsilon(y)|^{2_\mu^*}}{|x-y|^\mu}dxdy.
\end{aligned}
$$
Together with \eqref{3.19}, \eqref{3.20}, \eqref{15:06}, \eqref{1121.1}, we get $t_0\to1$.
Hence, we have
$$
\begin{aligned}
\Phi_{\lambda,R}(t_0 u_\varepsilon)
&\leq \max_{t\ge 0}\left\{
\frac{t^2}{2}\int_{\Omega_\Gamma} |\nabla u_\varepsilon|^2 dx
-\frac{t^{2\cdot 2_\mu^*}}{2\cdot 2_\mu^*}
\int_{\Omega_\Gamma}\int_{\Omega_\Gamma}
\frac{|u_\varepsilon(x)|^{2_\mu^*}|u_\varepsilon(y)|^{2_\mu^*}}{|x-y|^\mu}dxdy
\right\} - C\varepsilon^2|\log\varepsilon| \\
&= \frac{N+2-\mu}{4N-2\mu}
\left(
\frac{\displaystyle\int_{\Omega_\Gamma} |\nabla u_\varepsilon|^2 dx}
{\displaystyle\left(\int_{\Omega_\Gamma}\int_{\Omega_\Gamma}
\frac{|u_\varepsilon(x)|^{2_\mu^*}|u_\varepsilon(y)|^{2_\mu^*}}{|x-y|^\mu}dxdy\right)^{\frac{N-2}{2N-\mu}}}
\right)^{\frac{2N-\mu}{N+2-\mu}}
- C\varepsilon^2|\log\varepsilon| \\
&= \frac{N+2-\mu}{4N-2\mu} S_{H,L}^{\frac{2N-\mu}{N+2-\mu}} + O(\varepsilon^{N-2}) - C\varepsilon^2|\log\varepsilon| \\
&< \frac{N+2-\mu}{4N-2\mu} S_{H,L}^{\frac{2N-\mu}{N+2-\mu}}.
\end{aligned}
$$
Finally, choose $T_0 > t_0$ sufficiently large such that $\Phi_{\lambda,R}(T_0 u_\varepsilon) < 0$. Then the path 
$$
\gamma(s) = s {T_0} u_\varepsilon, \quad s\in [0,1],
$$
belongs to $\Gamma_{\lambda,R}$. Therefore, we have
$$
c_{\lambda,R} \leq \max_{s\in[0,1]} \Phi_{\lambda,R}(\gamma(s)) \leq \max_{t\ge 0} \Phi_{\lambda,R}(t u_\varepsilon) < \frac{N+2-\mu}{4N-2\mu} S_{H,L}^{\frac{2N-\mu}{N+2-\mu}}.
$$
Together with $c_{\lambda,R} \geq \beta > 0$, the proof is complete.
\end{proof}

\begin{Lem}\label{L3.3}
If $\{u_n\} \subset E_{\lambda,R}$ is a $\rm{(PS)}_c$ sequence for $\Phi_{\lambda,R},$ then $\{u_n\}$ is bounded in $E_{\lambda,R}$.
\end{Lem}

\begin{proof}
Let $\{u_n\}\subset E_{\lambda,R}$ be a $\rm{(PS)}_c$ sequence for $\Phi_{\lambda,R}$, by $(f_3)$, $(g_6)$, the definition of $F_1$, and Lemma \ref{L3.1}, we have
\begin{equation}\label{3.5}
\begin{aligned}
&c + o_n(1)\left(1+\|u_n\|_{\lambda,R}\right)\\
&\geq \Phi_{\lambda,R}(u_n) - \frac{1}{2}\Phi'_{\lambda,R}(u_n)[u_n] \\
&= \vartheta\int_{B_R(0)} \left( F_1(u_n) - \frac{1}{2} F_1'(u_n) u_n \right) dx + \int_{B_R(0)} \left( \frac{1}{2} g_2(x,u_n) u_n - G_2(x,u_n) \right) dx \\
&\quad + \frac{2^*_\mu}{4} \int_{B_R(0)} \left( \frac{1}{|x|^\mu} * G_1(x,|u_n|^2) \right) g_1(x,|u_n|^2) |u_n|^2 dx \\
&\quad - \frac{2^*_\mu}{8} \int_{B_R(0)} \left( \frac{1}{|x|^\mu} * G_1(x,|u_n|^2) \right) G_1(x,|u_n|^2) dx\\
&\geq \frac{2_{\mu}^*}{8}\int_{B_R(0)} \left(\frac{1}{|x|^\mu} * G_1(x,|u_n|^2)\right) G_1(x,|u_n|^2) dx.
\end{aligned}
\end{equation}
Notice that $g_1(x,t)t \leq \displaystyle \frac{2_{\mu}^*}{2}G_1(x,t)$ for $t\geq 0$, we obtain 
\begin{equation}\label{3.6}
\int_{B_R(0)} \left(\frac{1}{|x|^\mu} * G_1(x,|u_n|^2)\right) g_1(x,|u_n|^2)|u_n|^2 dx
\leq C\left( 1 + o_n(1)\|u_n\|_{\lambda,R}\right).
\end{equation}
Since $G_1(x,|u_n|^2)= \displaystyle \frac{2}{2_{\mu}^*}|u_n|^{2_{\mu}^*}$ in $\Omega_\Gamma'$, we have
\begin{equation}\label{1119.1}
\begin{aligned}
\int_{B_R(0)} \left(\frac{1}{|x|^\mu} * G_1(x,|u_n|^2)\right) G_1(x,|u_n|^2) dx
&=\int_{B_R(0)}\int_{B_R(0)} \frac{G_1(x,|u_n(x)|^2)G_1(y,|u_n(y)|^2)}{|x-y|^\mu} dxdy \\
&\geq \frac{4}{(2^*_\mu)^2} \int_{\Omega'_\Gamma}\int_{\Omega'_\Gamma} \frac{|u_n(x)|^{2^*_\mu}|u_n(y)|^{2^*_\mu}}{|x-y|^\mu} dxdy \\
&\geq C \left( \int_{\Omega'_\Gamma} |u_n|^{2^*_\mu} dx \right)^2.
\end{aligned}
\end{equation}
Choosing $s\in(2, {2_{\mu}^*})$, from $(f_2)$, \eqref{3.5}, \eqref{1119.1}, and H\"{o}lder's inequality, we obtain
\begin{equation}\label{3.7}
\int_{\Omega_\Gamma'} F_2'(u_n)u_n dx\leq C\int_{\Omega_\Gamma'} |u_n|^s dx \leq C\left(\int_{\Omega_\Gamma'} |u_n|^{2_{\mu}^*} dx\right)^{s/{2_{\mu}^*}} \leq C\left(1+\|u_n\|_{\lambda,R}^{s/\left(2\cdot{2_{\mu}^*}\right)}\right)
\end{equation}
for $n$ large enough. By $(f_1)$, \eqref{3.6}, \eqref{3.7}, and $g_2(x,t)t \leq \ell t^2$ for $x\in B_R(0)\setminus \Omega_\Gamma',$
we obtain
\begin{align*}
&\|u_n\|_{\lambda,R}^2\leq \int_{B_R(0)} \big(|\nabla u_n|^2 + (\lambda V(x)+1+\vartheta)|u_n|^2\big) dx \\
&\leq o_n(1) \|u_n\|_{\lambda,R}+\int_{B_R(0)} g_2(x, u_n) u_n dx+\frac{2_{\mu}^*}{2}\int_{B_R(0)} \left(\frac{1}{|x|^\mu} * G_1(x,|u_n|^2)\right) g_1(x,|u_n|^2)|u_n|^2 dx \\
&\leq  o_n(1) \|u_n\|_{\lambda,R}+\vartheta \int_{\Omega_\Gamma'} F_2'(u_n) u_n dx + \ell \int_{B_R(0)\setminus \Omega_\Gamma'} |u_n|^2 dx\\
&\quad+\frac{2_{\mu}^*}{2}\int_{B_R(0)} \left(\frac{1}{|x|^\mu} * G_1(x,|u_n|^2)\right)g_1(x,|u_n|^2)|u_n|^2 dx\\
&\leq C\left(1+\|u_n\|_{\lambda,R}^{s/\left(2\cdot{2_{\mu}^*}\right)}\right)+\ell\|u_n\|_{\lambda,R}^2+C\left( 1 + o_n(1)\|u_n\|_{\lambda,R}\right).
\end{align*}
Therefore, we have
$$
(1-\ell)\|u_n\|_{\lambda,R}^2 \leq C\left(1+\|u_n\|_{\lambda,R}^{s/\left(2\cdot{2_{\mu}^*}\right)}\right) + C\left( 1 + o_n(1)\|u_n\|_{\lambda,R}\right).
$$
If $\|u_n\|_{\lambda,R} \to +\infty$, then $1-\ell \leq 0$,
which contradicts $0<\ell<1$. Therefore, $\{u_n\}$ is bounded in $E_{\lambda,R}$. This completes the proof.
\end{proof}

Using similar estimates of Lemma \ref{L3.3}, we have the following uniform boundedness result.

\begin{Cor}\label{C3.4}
For each fixed $\vartheta>0$, let $u_n\in E_{\lambda_n,R_n}$ with $\lambda_n\to+\infty$ and $R_n\ge R_0$, where $R_0>0$ is sufficiently large. Assume that $\{\Phi_{\lambda_n,R_n}(u_n)\}$ is bounded in $\mathbb{R}$ and
$$
\|\Phi_{\lambda_n,R_n}'(u_n)\|_{\lambda_n,R_n}^*\to 0.
$$
Then $\{\|u_n\|_{\lambda_n,R_n}\}$ is also bounded.
\end{Cor}

Next, for $j\in\{1,2,\dots,k\}$, we denote by $c_j$ the minimax level of mountain pass theorem with the functional $\Phi_j:H_0^1(\Omega_j)\to\mathbb{R}$, defined by
$$
\Phi_j(u) = \frac12 \int_{\Omega_j} \big(|\nabla u|^2 + \left(1+\vartheta\right)|u|^2 - \vartheta|u|^2\log|u|^2\big) dx - \frac{1}{2\cdot 2^*_\mu} \int_{\Omega_j}\int_{\Omega_j} \frac{|u(x)|^{2^*_\mu}|u(y)|^{2^*_\mu}}{|x-y|^\mu} dxdy.
$$
If $u$ is a critical point of the energy functional $\Phi_j$, we say that $u$ is a weak solution of the problem
\begin{equation}\label{1125}
\begin{cases}
-\Delta u + u = \left(\dfrac{1}{|x|^\mu} * |u|^{2_{\mu}^*}\right)|u|^{2_{\mu}^*-2}u+ \vartheta u\log u^2, & x\in\Omega_j,\ j\in \{1,2,\dots,k\}.\\
u = 0, & x\in\partial\Omega_j.
\end{cases}
\end{equation}

The technique we shall apply in order to prove Theorem \ref{T1.1} includes the comparison between some energy levels of the functional associated with \eqref{1.1} with the energy levels associated with other auxiliary problems related to \eqref{1.1}, as well as the study of the behavior of some $\rm{(PS)}_c$ sequences.

In this regard, we prove the following results.

\begin{Lem}\label{L1125}
There exists $\vartheta^*>0$ such that, for all $\vartheta\geq \vartheta^*$, we have
$$
c_j\in \left(0,\,\frac{1}{k+1} c^*\right),
\quad \forall \ j\in \{1,2,\dots,k\}.
$$
\end{Lem}

\begin{proof}
For each $j \in \{1,2,\dots,k\}$, we fix $x_j \in \Omega_j$ and a nonnegative function $\phi_j \in C_0^\infty(\Omega_j)\setminus \{0\}$. Extending $\phi_j$ by zero outside $\Omega_j$, we define
$$
\phi_{\vartheta,j}(x) = \phi_j\big(x_j + \sqrt{\vartheta}(x - x_j)\big).
$$
Since $\phi_j$ has compact support in $\Omega_j$, we have $\phi_{\vartheta,j} \in H_0^1(\Omega_j)$ for $\vartheta>0$ large enough. Observe that there exists $t_{\vartheta,j} \in (0,+\infty)$ such that
$$
c_j \leq \Phi_j(t_{\vartheta,j}\phi_{\vartheta,j}) = \max_{t\geq 0}\Phi_j(t\phi_{\vartheta,j}).
$$
Therefore, we have
$$
\begin{aligned}
t_{\vartheta,j}^2 \int_{\Omega_j} \big(|\nabla\phi_{\vartheta,j}|^2 + |\phi_{\vartheta,j}|^2\big) dx
&= \vartheta t_{\vartheta,j}^2 \int_{\Omega_j} |\phi_{\vartheta,j}|^2 \log\big|t_{\vartheta,j}\phi_{\vartheta,j}\big|^2 dx \\
&\quad + t_{\vartheta,j}^{2\cdot 2^*_\mu} \int_{\Omega_j}\int_{\Omega_j} \frac{|\phi_{\vartheta,j}(x)|^{2^*_\mu} |\phi_{\vartheta,j}(y)|^{2^*_\mu}}{|x-y|^\mu} dxdy.
\end{aligned}
$$
By a change of variables, we obtain
$$
\begin{aligned}
&\int_{\Omega_j} \left(|\nabla\phi_j|^2 + \frac{1}{\vartheta}|\phi_j|^2\right) dx\\
&= \int_{\Omega_j} |\phi_j|^2 \log\big|t_{\vartheta,j}\phi_j\big|^2 dx + \vartheta^{-\frac{N+2-\mu}{2}} t_{\vartheta,j}^{2\cdot 2^*_\mu - 2}
\int_{\Omega_j}\int_{\Omega_j} \frac{|\phi_j(x)|^{2^*_\mu} |\phi_j(y)|^{2^*_\mu}}{|x-y|^\mu} dxdy \\
&\geq \int_{\Omega_j} |\phi_j|^2 \log\big|t_{\vartheta,j}\phi_j\big|^2 dx.
\end{aligned}
$$
Thus, for $\vartheta >0$ sufficiently large, we have
$$
\log t_{\vartheta,j}^2 \int_{\Omega_j} |\phi_j|^2 dx
\leq \int_{\Omega_j} \big(|\nabla\phi_j|^2 + |\phi_j|^2\big) dx
- \int_{\Omega_j} |\phi_j|^2 \log|\phi_j|^2 dx,
$$
which implies that $\{t_{\vartheta,j}\}$ is bounded. Moreover, we deduce that
$$
\begin{aligned}
0 < c_j &\leq \Phi_j(t_{\vartheta,j}\phi_{\vartheta,j}) \\
&= \Phi_j(t_{\vartheta,j}\phi_{\vartheta,j}) - \frac12 \Phi_j'(t_{\vartheta,j}\phi_{\vartheta,j})(t_{\vartheta,j}\phi_{\vartheta,j}) \\
&= \frac{\vartheta}{2} t_{\vartheta,j}^2 \int_{\Omega_j} |\phi_{\vartheta,j}|^2 dx + \left(\frac{1}{2} - \frac{1}{2\cdot 2^*_\mu}\right) t_{\vartheta,j}^{2\cdot 2^*_\mu}
\int_{\Omega_j}\int_{\Omega_j} \frac{|\phi_{\vartheta,j}(x)|^{2^*_\mu} |\phi_{\vartheta,j}(y)|^{2^*_\mu}}{|x-y|^\mu} dxdy \\
&= \frac{1}{2} \vartheta^{1-\frac{N}{2}} t_{\vartheta,j}^2 \int_{\Omega_j} |\phi_j|^2 dx + \left(\frac{1}{2} - \frac{1}{2\cdot 2^*_\mu}\right) \vartheta^{\frac{\mu}{2}-N} t_{\vartheta,j}^{2\cdot 2^*_\mu}
\int_{\Omega_j}\int_{\Omega_j} \frac{|\phi_j(x)|^{2^*_\mu} |\phi_j(y)|^{2^*_\mu}}{|x-y|^\mu} dxdy.
\end{aligned}
$$
Since $N \geq 4$, $0 < \mu < 4$, and $\{t_{\vartheta,j}\}$ is bounded, we have
$$
\Phi_j(t_{\vartheta,j}\phi_{\vartheta,j}) \to 0 \quad \text{as } \vartheta \to +\infty,
$$
which implies that
$c_j \to 0$ as $\vartheta \to +\infty$.
Hence, there exists $\vartheta^* > 0$ such that
$$
c_j \in \left(0, \frac{1}{k+1}c^*\right), \quad \forall \ j \in \{1,2,\dots,k\} \text{ and } \vartheta \in [\vartheta^*,+\infty). 
$$
\end{proof}

\begin{Cor}\label{C1125}
In particular, Lemma $\ref{L1125}$ implies that
\begin{equation}\label{1125.1}
\sum_{j=1}^{k} c_j \in \left(0,c^*\right). 
\end{equation} 
\end{Cor}

Since we are considering the critical case, we need to show where the compactness condition is recovered.

\begin{Prop}\label{P3.5}
For each fixed $\lambda>0$ and $R>0$ large enough, the functional $\Phi_{\lambda,R}$ satisfies the $\rm{(PS)}_c$ condition for all $c < c^*$.
\end{Prop}

\begin{proof}
Let $\{u_n\} \subset E_{\lambda,R}$ be a $\rm{(PS)}_c$ sequence of $\Phi_{\lambda,R}$ with $c < c^*$, it follows from Lemma \ref{L3.3} that $\{u_n\}$ is bounded in $E_{\lambda,R}$. Therefore, up to a subsequence (still denoted by $\{u_n\}$), there exists $u \in E_{\lambda,R}$ such that
\begin{equation}\label{3.8}
u_n \rightharpoonup u \text{ in } E_{\lambda,R},\quad
u_n \to u \text{ in } L^q(B_R(0)),\ 2 \leq q < 2^*,\quad
u_n(x) \to u(x) \text{ a.e. in } B_R(0).
\end{equation}
Choose $1 < p < 2 < q < 2^*$, by the properties of $F_1$, there exists a constant $C > 0$ such that
\begin{equation}\label{1119.2}
|F_1'(t)| \leq C\left(|t|^{p-1} + |t|^{q-1}\right), \quad \forall t\in\mathbb{R}.
\end{equation}
By \eqref{3.8}, \eqref{1119.2}, and H\"{o}lder's inequality, we obtain
\begin{equation}\label{3.9}
\begin{aligned}
&\left| \int_{B_R(0)} F_1'(u_n)(u_n - u) dx \right| \leq C \int_{B_R(0)} \big(|u_n|^{p-1} + |u_n|^{q-1}\big) |u_n - u| dx \\
&\leq C \left( \|u_n\|_{L^p(B_R(0))}^{p-1} \|u_n - u\|_{L^p(B_R(0))} + \|u_n\|_{L^q(B_R(0))}^{q-1} \|u_n - u\|_{L^q(B_R(0))} \right) \to 0
\end{aligned} 
\end{equation}
as $n \to \infty$. Similarly, we obtain
$$
\int_{B_R(0)} g_2(x,u_n)(u_n - u)dx\to 0 \quad \text{ as } n \to \infty.
$$
Using the growth properties of $F_1$, $G_2$, and Lebesgue's theorem, we have
$$
\int_{B_R(0)} F'_1(u_n){u_n}dx \to \int_{B_R(0)} F'_1(u){u}dx, \quad \int_{B_R(0)} g_2(x,u_n){u_n}dx \to \int_{B_R(0)} g_2(x,u){u}dx
$$
and
$$ 
\int_{B_R(0)} F_1(u_n)dx \to \int_{B_R(0)} F_1(u)dx, \quad \int_{B_R(0)} G_2(x,u_n)dx \to \int_{B_R(0)} G_2(x,u)dx.
$$
Furthermore, by Lemma \ref{L2.4} and the Hardy-Littlewood-Sobolev inequality, we obtain
\begin{equation}\label{1120.1}
\begin{aligned}
\int_{B_R(0)} \left(\frac{1}{|x|^\mu} * G_1(x,|u_n|^2)\right) &G_1(x,|u_n|^2) dx = \int_{B_R(0)} \left(\frac{1}{|x|^\mu} * G_1(x,|u|^2)\right) G_1(x,|u|^2) dx \\
&\quad + \frac{4}{(2_\mu^*)^2} \int_{\Omega_\Gamma'}\int_{\Omega_\Gamma'} \frac{|u_n(x)-u(x)|^{2_\mu^*}|u_n(y)-u(y)|^{2_\mu^*}}{|x-y|^\mu} dxdy + o_n(1).
\end{aligned}
\end{equation}
Using \eqref{3.8}, we have
\begin{equation}\label{20:38}
\begin{aligned}
\Phi_{\lambda,R}(u_n) &= \Phi_{\lambda,R}(u) + \frac{1}{2} \int_{B_R(0)} \big( |\nabla(u_n-u)|^2 + (\lambda V(x)+1+\vartheta)|u_n-u|^2 \big) dx \\
&\quad - \frac{1}{2\cdot 2^*_\mu} \int_{\Omega'_\Gamma} \int_{\Omega'_\Gamma} \frac{|u_n(x)-u(x)|^{2^*_\mu}|u_n(y)-u(y)|^{2^*_\mu}}{|x-y|^\mu} dxdy + o_n(1).
\end{aligned}
\end{equation}
For any fixed $\varphi \in E_{\lambda,R}$, we have
$$
\begin{aligned}
\Phi'_{\lambda,R}(u_n)[\varphi]
&= \int_{B_R(0)} \left(\nabla u_n \cdot \nabla \varphi + (\lambda V(x)+1+\vartheta)u_n \varphi\right) dx  + \int_{B_R(0)} \left(\vartheta F_1'(u_n)- g_2(x,u_n)\right)\varphi dx\\
&\quad - \frac{2_{\mu}^*}{2} \int_{B_R(0)} \left(\frac{1}{|x|^\mu} * G_1(x,|u_n|^2)\right) g_1(x,|u_n|^2) u_n \varphi dx.
\end{aligned}
$$
Passing to the limit, together with \eqref{3.8}, we conclude that
$\Phi'_{\lambda,R}(u)[\varphi]= 0$ for all $\varphi \in E_{\lambda,R}$.
Thus, $\Phi'_{\lambda,R}(u) = 0$. 
By Lemma \ref{L2.4} and the properties of $F_1$, $g_2$, we obtain
\begin{align}\label{3.15}
&o_n(1) = \langle \Phi'_{\lambda,R}(u_n),u_n\rangle - \langle \Phi'_{\lambda,R}(u),u\rangle \notag\\
&= \int_{B_R(0)} \Big( |\nabla u_n|^2 - |\nabla u|^2 + (\lambda V(x)+1+\vartheta)\big(|u_n|^2 - |u|^2\big) \Big) dx \notag\\
&\quad - \frac{2^*_\mu}{2}\int_{B_R(0)} \left( \left( \frac{1}{|x|^\mu} * G_1(x,|u_n|^2) \right) g_1(x,|u_n|^2)|u_n|^2 - \left( \frac{1}{|x|^\mu} * G_1(x,|u|^2) \right) g_1(x,|u|^2)|u|^2 \right) dx \notag\\
&\quad + \int_{B_R(0)} \Big( \vartheta F_1'(u_n)u_n - \vartheta F_1'(u)u \Big) dx - \int_{B_R(0)} \Big( g_2(x,u_n)u_n - g_2(x,u)u \Big) dx \notag \\
&= \int_{B_R(0)} \Big( |\nabla(u_n - u)|^2 + (\lambda V(x)+1+\vartheta)|u_n - u|^2 \Big) dx \notag\\
&\quad- \int_{\Omega'_\Gamma}\int_{\Omega'_\Gamma} \frac{|u_n(x)-u(x)|^{2^*_\mu}|u_n(y)-u(y)|^{2^*_\mu}}{|x-y|^\mu} dx dy + o_n(1).
\end{align} 
Since $\{u_n - u\}$ is bounded in $E_{\lambda,R}$, it follows from \eqref{3.15} that there exists $b \geq 0$ such that
\begin{equation}\label{3.16}
\int_{B_R(0)} \Big( |\nabla(u_n - u)|^2 + (\lambda V(x)+1+\vartheta)|u_n - u|^2 \Big) dx \to b
\end{equation}
and
\begin{equation}\label{20:37}
\int_{\Omega_\Gamma'}\int_{\Omega_\Gamma'} \frac{|u_n(x)-u(x)|^{2^*_\mu}|u_n(y)-u(y)|^{2^*_\mu}}{|x-y|^\mu} dxdy \to b.
\end{equation}
By the definition of $S_{H,L}$, we have
\begin{equation}\label{3.17}
\begin{aligned}
&S_{H,L} \left( \int_{\Omega_\Gamma'}\int_{\Omega_\Gamma'} \frac{|u_n(x)-u(x)|^{2^*_\mu}|u_n(y)-u(y)|^{2^*_\mu}}{|x-y|^\mu} dxdy \right)^{\frac{N-2}{2N-\mu}}\\
&\leq \int_{B_R(0)} |\nabla(u_n-u)|^2 dx \\
&\leq \int_{B_R(0)} \big( |\nabla(u_n-u)|^2 + (\lambda V(x)+1+\vartheta)|u_n-u|^2 \big) dx.
\end{aligned}
\end{equation}
Letting $n \to \infty$ in \eqref{3.17}, by \eqref{3.16} and \eqref{20:37}, we obtain
$S_{H,L} b^{\frac{N-2}{2N-\mu}} \leq b$.
Thus, we have
$$
b = 0 \quad \text{ or } \quad b \geq S_{H,L}^{\frac{2N-\mu}{N+2-\mu}}.
$$
From the properties of $F_1$, $g_1$, $g_2$, and Lemma \ref{L3.1}, we obtain
\begin{equation}\label{3.18}
\begin{aligned}
\Phi_{\lambda,R}(u) &= \Phi_{\lambda,R}(u) - \frac{1}{2} \langle \Phi'_{\lambda,R}(u), u \rangle \\
&= \int_{B_R(0)} \vartheta \left( F_1(u) - \frac{1}{2} F_1'(u) u \right) dx + \int_{B_R(0)} \left( \frac{1}{2} g_2(x,u) u - G_2(x,u) \right) dx \\
&\quad + \frac{2_{\mu}^*}{8} \int_{B_R(0)} \left( \frac{1}{|x|^\mu} * G_1(x,|u|^2) \right) \big( 2 g_1(x,|u|^2) |u|^2 - G_1(x,|u|^2) \big) dx \\
&\geq \frac{2_{\mu}^*}{8} \int_{B_R(0)} \left( \frac{1}{|x|^\mu} * G_1(x,|u|^2) \right) \big( g_1(x,|u|^2) |u|^2 - G_1(x,|u|^2) \big) dx \geq 0.
\end{aligned} 
\end{equation}
Consequently, it follows from \eqref{20:38} that
$$
c = \lim_{n\to\infty} \Phi_{\lambda,R}(u_n) = \Phi_{\lambda,R}(u) + \left(\frac{1}{2} - \frac{1}{2\cdot 2^*_\mu}\right) b = \Phi_{\lambda,R}(u) + \frac{N+2-\mu}{4N-2\mu} b \geq \frac{N+2-\mu}{4N-2\mu} b.
$$
If $b > 0$, then
$$
c \geq \frac{N+2-\mu}{4N-2\mu} S_{H,L}^{\frac{2N-\mu}{N+2-\mu}} = c^*,
$$
which contradicts $c < c^*$. Thus, $b = 0$ and $\|u_n - u\|_{\lambda,R} \to 0$ as $n \to \infty$.
This completes the proof.
\end{proof}

\begin{Lem}\label{L3.7}
For each fixed $\lambda > 0$ and $R > 0$ large enough, the functional $\Phi_{\lambda,R}$ possesses a nontrivial critical point $u_{\lambda,R} \in E_{\lambda,R}$ such that
$\Phi_{\lambda,R}(u_{\lambda,R}) = c_{\lambda,R}$.
\end{Lem}

\begin{proof}
By Lemma \ref{L3.2}, $\Phi_{\lambda,R}$ has the mountain pass geometry. Hence, there exists a $\rm{(PS)}_{c_{\lambda,R}}$ sequence $\{u_n\}\subset E_{\lambda,R}$. By Lemma \ref{L3.6}, we have
$0 < c_{\lambda,R} < c^*$.
Therefore, from Proposition \ref{P3.5} and up to a subsequence, we obtain
$$
u_n \to u_{\lambda,R} \quad \text{ in } E_{\lambda,R}.
$$
Since $\Phi_{\lambda,R} \in C^1(E_{\lambda,R},\mathbb R)$, passing to the limit gives
$$
\Phi_{\lambda,R}(u_{\lambda,R}) = c_{\lambda,R}
\qquad \text{and} \qquad
\Phi_{\lambda,R}'(u_{\lambda,R}) = 0.
$$
It follows from $c_{\lambda,R} > 0$ that
$u_{\lambda,R} \neq 0$.
Thus, $\Phi_{\lambda,R}$ possesses a nontrivial critical point $u_{\lambda,R}$.
\end{proof}

\section{The $\rm{(PS)}_{\infty,R}$ condition}
In the sequel, for each $R>0$, we study the behavior of a $\rm{(PS)}_{\infty,R}$ sequence for $\Phi_{\lambda,R}$, that is, a sequence $\{u_n\} \subset E_{\lambda_n,R}$ satisfying
$$
\begin{aligned}
&u_n \in E_{\lambda_n,R} \quad \text{and} \quad \lambda_n \to \infty, \\
&\Phi_{\lambda_n,R}(u_n) \to c \quad \text{and} \quad \|\Phi'_{\lambda_n,R}(u_n)\|_{\lambda_n,R}^* \to 0 \quad \text{ as } n \to \infty.
\end{aligned}
$$

\begin{Prop}\label{P4.1}
Let $\{u_n\}\subset E_{\lambda_n,R}$ be a $\rm{(PS)}_{\infty,R}$ sequence with $c\in (0,c^*)$. Then for some subsequence, still denoted by $\{u_n\}$, there exists $u\in H_0^1(\Omega)$ such that
$$
u_n \rightharpoonup u \quad \text{in } H_0^1(B_R(0)).
$$
Moreover,\\
$(i)$~$\|u_n - u\|_{\lambda_n,R} \to 0,$ and hence, $u_n \to u$ in $H_0^1(B_R(0));$\\
$(ii)$~$u\equiv0$ in $B_R(0)\setminus\Omega_\Gamma$ and $u$ is a weak solution of
\begin{equation}\label{4.1}
\begin{cases}
-\Delta u + u = \displaystyle\left(\int_{\Omega_\Gamma} \frac{|u(y)|^{2^*_\mu}}{|x-y|^\mu} dy\right)|u|^{{2^*_\mu}-2}u+\vartheta u\log u^2, & x\in \Omega_\Gamma,\\
u = 0, & x\in \partial\Omega_\Gamma;
\end{cases}
\end{equation}
$(iii)$~$u_n$ also satisfies
$$
\begin{aligned}
&\lambda_n \int_{B_R(0)} V(x)|u_n|^2 dx \to 0, \qquad \|u_n\|_{\lambda_n,B_R(0)\setminus\Omega_\Gamma}^2 \to 0,\\
&\|u_n\|_{\lambda_n,\Omega_j'}^2 \longrightarrow \int_{\Omega_j} \big(|\nabla u|^2 + |u|^2\big) dx \quad \text{ for every } j\in \Gamma.
\end{aligned}
$$
\end{Prop}

\begin{proof}
By Corollary \ref{C3.4}, there exists $C > 0$ such that
$\|u_n\|_{\lambda_n,R} \leq C.$
Thus, $\{u_n\}$ is bounded in $H_0^1(B_R(0))$. Passing to a subsequence, there exists $u \in H_0^1(B_R(0))$ such that
\begin{equation}\label{4.2}
u_n \rightharpoonup u \ \text{in } H_0^1(B_R(0)), \quad
u_n \to u \ \text{in } L^q (B_R(0)), \ 2\leq q<2^*, \quad
u_n(x) \to u(x) \ \text{a.e. in } B_R(0).
\end{equation}
For each $m \in \mathbb{N}$, define
$C_m = \left\{ x \in B_R(0): V(x) \geq \frac{1}{m} \right\}$, we have
$$
\int_{C_m} |u_n|^2 dx \leq \frac{m}{\lambda_n} \int_{C_m} \lambda_n V(x)|u_n|^2 dx \nonumber \leq \frac{m}{\lambda_n}\|u_n\|_{\lambda_n,R}^2 \leq \frac{C}{\lambda_n}.
$$
Letting $n \to +\infty$ and using Fatou's lemma, we obtain
$$
\int_{C_m} |u|^2 dx = 0, \quad m \in \mathbb{N}.
$$
Then $u(x)=0$ on $\bigcup\limits_{m=1}^{+\infty} C_m = B_R(0)\setminus \overline{\Omega}$, so $u|_{\Omega_j}\in H_0^1(\Omega_j), j\in\{1,\dots,k\}$. From this, we are able to prove $(i)$-$(iii)$.\\
$(i)$~Since $u=0$ in $B_R(0)\setminus\overline{\Omega}$ and $\Phi'_{\lambda_n,R}(u_n)u_n = \Phi'_{\lambda_n,R}(u_n)u = o_n(1)$, we obtain
$$
\begin{aligned}
\|u_n - u\|_{\lambda_n,R}^2 &= \Phi'_{\lambda_n,R}(u_n)[u_n] - \Phi'_{\lambda_n,R}(u_n)[u]\\
&\quad+ \frac{2^*_\mu}{2}\int_{B_R(0)}\left(\frac{1}{|x|^\mu} * G_1(x,|u_n|^2)\right)g_1(x,|u_n|^2)u_n(u_n - u)dx+ o_n(1),
\end{aligned}
$$
then 
$$
\|u_n - u\|_{\lambda_n,R}^2=\frac{2^*_\mu}{2}\int_{B_R(0)}\left(\frac{1}{|x|^\mu} * G_1(x,|u_n|^2)\right)g_1(x,|u_n|^2)u_n(u_n - u)dx + o_n(1).
$$
As in the proof of Proposition \ref{P3.5}, we have $\|u_n - u\|_{\lambda_n,R}^2 \to 0$, that is, $u_n \to u$ in $H_0^1(B_R(0))$.\\
$(ii)$~Since $u \in H_0^1(B_R(0))$ and $u = 0$ in $B_R(0)\setminus \overline{\Omega}$, we deduce that $u \in H_0^1(\Omega)$, or equivalently, $u|_{\Omega_j} \in H_0^1(\Omega_j)$ for $j=1,\dots,k$. Moreover, $u_n \to u$ in $H_0^1(B_R(0))$ together with $\Phi'_{\lambda_n,R}(u_n)\varphi \to 0$ as $n\to+\infty$ for each $\varphi \in C_0^\infty(\Omega_j)$ with $j\in\Gamma$, implies that
$$
\begin{aligned}
&\int_{\Omega_j} \big(\nabla u \cdot \nabla \varphi + (1+\vartheta)u \varphi\big) dx-\frac{2_{\mu}^*}{2}\int_{\Omega_j} \left(\frac{1}{|x|^\mu} * G_1(x,|u|^2)\right) g_1(x,|u|^2)u \varphi dx\\
&\quad+\vartheta\int_{\Omega_j} F_1'(u)\varphi dx-\vartheta\int_{\Omega_j} {F}_2'(u) \varphi dx=0.
\end{aligned}
$$
from which it follows that $u|_{\Omega_\Gamma}$ is a solution for problem \eqref{4.1}.\\
On the other hand, for each $j \in \{1,\cdots,k\}\setminus\Gamma$, we have
$$
\begin{aligned}
&\int_{\Omega_j} \big(|\nabla u|^2 + (1+\vartheta)|u|^2\big) dx-\frac{2_{\mu}^*}{2}\int_{\Omega_j} \left(\frac{1}{|x|^\mu} * G_1(x,|u|^2)\right) g_1(x,|u|^2)|u|^2 dx\\
&\quad+\vartheta\int_{\Omega_j} F_1'(u)u dx-\int_{\Omega_j} \widetilde{F}_2'(u)u dx=0.
\end{aligned}
$$
Since $\widetilde{F}_2'(u)u \leq \ell|u|^2$,
by $(f_1)$, $(g_5)$, and the Hardy-Littlewood-Sobolev inequality, we obtain
$$
\int_{\Omega_j} \big(|\nabla u|^2 + |u|^2\big) dx \le (\ell + C b_0) \int_{\Omega_j} |u|^2 dx.
$$
Choosing $\ell>0$ and $b_0>0$ sufficiently small, we get
$u \equiv 0$ in $\Omega_j$.
Hence, $u \equiv 0$ in $B_R(0)\setminus \Omega_\Gamma$.\\
$(iii)$~From $(i)$, we have
$$
\lambda_n \int_{B_R(0)} V(x)|u_n|^2 dx = \lambda_n \int_{B_R(0)} V(x)|u_n - u|^2 dx \leq \|u_n - u\|_{\lambda_n,R}^2 \to 0.
$$
Moreover, by $(i)$ and $(ii)$, we obtain
$\|u_n\|_{\lambda_n,B_R(0)\setminus\Omega_\Gamma}^2 \to 0$ and
$$
\|u_n\|_{\lambda_n,\Omega_j'}^2 \to \int_{\Omega_j} \big(|\nabla u|^2 + |u|^2\big) dx, \quad \text{ for every } j\in\Gamma.
$$
This completes the proof.
\end{proof}

With a few modifications in the arguments in the proof of Proposition \ref{P4.1} and using Corollary \ref{C3.4}, we also have the result below that will be used later.

\begin{Prop}\label{P4.2}
Let $\{u_n\}\subset E_{\lambda_n, R_n}$ be a $\rm{(PS)}_{\infty,R_n}$ sequence with $c\in (0,c^*)$ and $R_n \to +\infty$, that is,
$$
\begin{aligned}
&u_n \in E_{\lambda_n,R_n} \quad \text{and} \quad \lambda_n, R_n \to \infty, \\
&\Phi_{\lambda_n,R_n}(u_n) \to c \quad \text{and} \quad \|\Phi'_{\lambda_n,R_n}(u_n)\|_{\lambda_n,R_n}^* \to 0 \quad \text{as } n \to \infty.
\end{aligned}
$$
Then for some subsequence, still denoted by $\{u_n\}$, there exists $u\in H_0^1(\Omega)$ such that
$$
u_n \rightharpoonup u \quad \text{ in } H^1(\mathbb{R}^N).
$$
Moreover,\\
$(i)$~$\|u_n - u\|_{\lambda_n,R_n} \to 0,$ and hence, $u_n \to u$ in $H^1(\mathbb{R}^N);$\\
$(ii)$~$u\equiv0$ in $\mathbb{R}^N\setminus\Omega_\Gamma$ and $u$ is a weak solution of
\begin{equation}\label{4.7}
\begin{cases}
-\Delta u + u = \displaystyle \left(\int_{\Omega_\Gamma} \frac{|u(y)|^{2_\mu^*}}{|x-y|^\mu} dy\right) |u|^{2_\mu^*-2} u +\vartheta u\log u^2, & x\in\Omega_\Gamma, \\
u = 0, & x\in\partial\Omega_\Gamma;
\end{cases}
\end{equation}
$(iii)$~$u_n$ also satisfies
$$
\begin{aligned}
&\lambda_n \int_{B_{R_n}(0)} V(x)|u_n|^2 dx \to 0, \qquad \|u_n\|_{\lambda_n,B_{R_n}(0)\setminus\Omega_\Gamma}^2 \to 0,\\
&\|u_n\|_{\lambda_n,\Omega_j'}^2 \longrightarrow \int_{\Omega_j} \big(|\nabla u|^2 + |u|^2\big) dx \quad \text{ for every } j\in \Gamma.
\end{aligned}
$$
\end{Prop}

\begin{proof}
By Corollary \ref{C3.4}, there exists $C>0$ such that
$\|u_n\|_{\lambda_n,R_n} \leq C$.
Thus, $\{u_n\}$ is bounded in $H^1(\mathbb{R}^N)$.
Up to a subsequence, there exists $u\in H^1(\mathbb{R}^N)$ such that
$$
u_n \rightharpoonup u \ \text{ in } H^1(\mathbb{R}^N), \quad
u_n \to u \ \text{ in } L_{\text{loc}}^q(\mathbb{R}^N), \ 2\leq q<2^*, \quad
u_n(x) \to u(x) \ \text{ a.e. in } \mathbb{R}^N.
$$
Arguing as in Proposition \ref{P4.1}, we obtain
$u = 0$ in $\mathbb{R}^N \setminus 
\overline\Omega$.\\
$(i)$~Let $0<R<R_n$ and $\eta_R\in C^\infty(\mathbb R^N)$ be a cut-off function such that
$$
0\leq \eta_R\leq 1,\quad 
\eta_R=0 \text{ in } B_{R/2}(0),\quad 
\eta_R=1 \text{ in } \mathbb{R}^N\setminus B_R(0),\quad
|\nabla\eta_R|\leq \frac{C}{R},
$$
where $C>0$ is a constant independent of $R$.
Since $\{\eta_R u_n\}$ is bounded in $E_{\lambda_n,R_n}$,
we have 
$$
\Phi'_{\lambda_n,R_n}(u_n) [\eta_R u_n] = o_n(1),
$$
that is,
$$
\begin{aligned}
&\int_{B_{R_n}(0)} \left( |\nabla u_n|^2 + \big(\lambda_n V(x)+1+\vartheta\big)|u_n|^2 \right)\eta_R dx\\
&= \frac{2^*_\mu}{2}\int_{B_{R_n}(0)} \left( \frac{1}{|x|^\mu} * G_1(x,|u_n|^2) \right) g_1(x,|u_n|^2)|u_n|^2 \eta_R dx - \vartheta\int_{B_{R_n}(0)} F_1'(u_n)\eta_R u_n dx \\
&\quad + \int_{B_{R_n}(0)} g_2(x,u_n)\eta_R u_n dx  - \int_{B_{R_n}(0)} u_n \nabla u_n \cdot \nabla \eta_R dx + o_n(1).
\end{aligned}
$$
Choosing $R>0$ such that $\Omega'_\Gamma \subset B_{R/2}(0)$,
by $(f_1)$, the definitions of $g_1,g_2$, and the proof of Proposition \ref{P3.5}, we obtain
$$
\int_{B_{R_n}(0)} \big(|\nabla u_n|^2 + (\lambda_n V(x)+1+\vartheta)|u_n|^2\big)\eta_R dx
\leq (\ell + C b_0)\int_{B_{R_n}(0)} |u_n|^2\eta_R dx + \frac{C}{R} + o_n(1).
$$
Therefore, by fixing $\zeta>0$ and passing to the limit in the last inequality, we have
\begin{equation}\label{4.8}
\limsup_{n\to\infty}\int_{\mathbb R^N\setminus B_R(0)} \big(|\nabla u_n|^2 + (\lambda_n V(x)+1)|u_n|^2\big)dx \leq \frac{C}{R} <\zeta.
\end{equation}
Since $g_2$ has subcritical growth, \eqref{4.8} ensures that
$$
\int_{B_{R_n}(0)} g_2(x,u_n)w dx \to \int_{B_{R_n}(0)} g_2(x,u) w dx, \quad \forall w \in C_0^\infty (\Omega_\Gamma)
$$
and
$$
\int_{B_{R_n}(0)} g_2(x,u_n)u_n dx \to \int_{B_{R_n}(0)} g_2(x,u) u dx.
$$
From the properties of $F_1$, we have
$$
\int_{B_{R_n}(0)} F_1'(u_n) w dx \to \int_{B_{R_n}(0)} F_1'(u) w dx, \quad \forall \ w \in C_0^\infty(\Omega_\Gamma).
$$
Moreover, by Lemma \ref{L2.4} and the Hardy-Littlewood-Sobolev inequality, we obtain
$$
\int_{B_{R_n}(0)} \left( \frac{1}{|x|^\mu} * G_1(x,|u_n|^2) \right) g_1(x,|u_n|^2) u_n w dx
\to \int_{B_{R_n}(0)} \left( \frac{1}{|x|^\mu} * G_1(x,|u|^2) \right) g_1(x,|u|^2) u w  dx.
$$
Recalling that
$\Phi'_{\lambda_n,R_n}(u_n)[w] = o_n(1)$ for all $w \in C_0^\infty(\Omega_\Gamma)$ and $\|u_n\|_{\lambda_n,R_n} \leq C$, we deduce that
\begin{equation}\label{11291318}
\begin{aligned}
&\int_{B_{R_n}(0)} \big(\nabla u \cdot \nabla w + (1+\vartheta) u w\big) dx + \vartheta\int_{B_{R_n}(0)} F_1'(u) w dx\\
&= \int_{B_{R_n}(0)} g_2(x,u) w dx + \frac{2^*_{\mu}}{2}\int_{B_{R_n}(0)} \left( \frac{1}{|x|^\mu} * G_1(x,|u|^2) \right) g_1(x,|u|^2) u w  dx.
\end{aligned}
\end{equation}
Thus, we have
\begin{equation}\label{11291312}
\begin{aligned}
&\int_{B_{R_n}(0)} \big(|\nabla u|^2 + (1+\vartheta)|u|^2\big) dx + \vartheta\int_{B_{R_n}(0)} F_1'(u) u dx\\
&= \int_{B_{R_n}(0)} g_2(x,u) u dx + \frac{2^*_{\mu}}{2}\int_{B_{R_n}(0)} \left( \frac{1}{|x|^\mu} * G_1(x,|u|^2) \right) g_1(x,|u|^2) |u|^2  dx.
\end{aligned}
\end{equation}
By \eqref{4.8} and the Sobolev embedding theorem, we have $u_n \to u$ in $L^q(\mathbb{R}^N)$ for all $2 \leq q < 2^*$.
Arguing as in \eqref{1120.1}-\eqref{3.17} in the proof of Proposition \ref{P3.5}, together with Fatou's lemma, we obtain
$$
S_{H,L} b^{\frac{N-2}{2N-\mu}} \leq \limsup_{n\to\infty} \|u_n - u\|_{\lambda_n,R_n}^2 \leq b,
$$
where
$$
b = \lim_{n\to\infty} \int_{\Omega_{\Gamma}'}\int_{\Omega_{\Gamma}'} \frac{|(u_n-u)(x)|^{2_\mu^*}|(u_n-u)(y)|^{2_\mu^*}}{|x-y|^\mu}dxdy.
$$
Similarly, using Fatou's lemma and the argument following \eqref{3.18}, we have
$$
c \geq \frac{N+2-\mu}{4N-2\mu} b.
$$
Since $\Phi_{\Gamma}(u) \geq 0$ and $c < c^*$, we conclude that $b = 0$. Hence,
$\|u_n - u\|_{\lambda_n,R_n} \to 0$. Thus, $(i)$ holds.

The proofs of $(ii)$ and $(iii)$ are similar to those of Proposition \ref{P4.1}, so we omit them.
\end{proof}

\begin{Lem}\label{L4.3}
Let $\{u_{\lambda,R}\}$ be a family of nontrivial solutions of problem \eqref{3.3} satisfying
$$
\sup_{\lambda>0} \left(\Phi_{\lambda,R}(u_{\lambda,R})\right) < c^*
$$
for $R>0$ sufficiently large. Then there exist $K_1>0$, $\lambda_0>0$ and $R_0>0$, independent of $\lambda$ and $R$, such that
$$
\|u_{\lambda,R}\|_{L^\infty(B_R(0))} \leq K_1, \quad \forall \ \lambda\geq \lambda_0,\ R\geq R_0.
$$
\end{Lem}

\begin{proof}
For each $\lambda>0$, $L>0$ and $\beta>1$, let
$$
u_{\lambda,L}= \min \{|u_{\lambda,R}|,L\},
\quad
z_{\lambda,L}=u_{\lambda,L}^{2(\beta-1)}u_{\lambda,R},
\quad
\omega_{\lambda,L}=u_{\lambda,R}u_{\lambda,L}^{\beta-1}.
$$
By the fact that $u_{\lambda,R}$ is a solution of \eqref{3.3} and taking $z_{\lambda,L}$ as a test function, we have
\begin{equation}\label{20:20}
\begin{aligned}
&\int_{B_R(0)} u_{\lambda,L}^{2(\beta-1)} |\nabla u_{\lambda,R}|^2 dx
+ 2(\beta-1)\int_{B_R(0)} u_{\lambda,L}^{2\beta-3} u_{\lambda,R} \nabla u_{\lambda,R}\cdot \nabla u_{\lambda,L} dx \\
&\quad + \int_{B_R(0)} \big(\lambda V(x)+1+\vartheta\big) u_{\lambda,L}^{2(\beta-1)} |u_{\lambda,R}|^2 dx
+\vartheta \int_{B_R(0)} F_1'(u_{\lambda,R}) u_{\lambda,L}^{2(\beta-1)} u_{\lambda,R} dx \\
&= \frac{2_\mu^*}{2}\int_{B_R(0)} \left(\frac{1}{|x|^\mu} * G_1(x,|u_{\lambda,R}|^2)\right) g_1(x,|u_{\lambda,R}|^2) u_{\lambda,L}^{2(\beta-1)} |u_{\lambda,R}|^2 dx \\
&\quad + \int_{B_R(0)} g_2(x,u_{\lambda,R}) u_{\lambda,L}^{2(\beta-1)} u_{\lambda,R} dx. 
\end{aligned}
\end{equation}
Using $F_1'(s)s\geq 0$ and the definition of $g_2$, we have
\begin{equation}\label{13:12}
g_2(x,t)t \leq C|t|^p, \quad 2<p<2^*.
\end{equation}
Moreover, by $(g_3)$ and the definitions of $g_1$, $G_1$, we obtain
$$
G_1(x,|u_{\lambda,R}|^2)\leq C |u_{\lambda,R}|^{2_\mu^*},
\quad
g_1(x,|u_{\lambda,R}|^2)|u_{\lambda,R}|^2\leq C |u_{\lambda,R}|^{2_\mu^*}.
$$
Thus, we have
\begin{equation}\label{20:52}
\begin{aligned}
&\int_{B_R(0)} \left(\frac{1}{|x|^\mu} * G_1(x,|u_{\lambda,R}|^2)\right) g_1(x,|u_{\lambda,R}|^2) u_{\lambda,L}^{2(\beta-1)} |u_{\lambda,R}|^2 dx\\
&\leq C \int_{B_R(0)} \left(\frac{1}{|x|^\mu} * |u_{\lambda,R}|^{2_\mu^*}\right) |u_{\lambda,R}|^{2_\mu^*-2} |\omega_{\lambda,L}|^2 dx.
\end{aligned}
\end{equation}
Set
$$
K_{\lambda,R}(x) := \left(\frac{1}{|x|^\mu} * |u_{\lambda,R}|^{2_\mu^*}\right) |u_{\lambda,R}|^{2_\mu^*-2}.
$$
By H\"{o}lder's inequality and the Hardy-Littlewood-Sobolev inequality, we have
\begin{equation}\label{21:00}
\begin{aligned}
\|K_{\lambda,R}\|_{L^{\frac{N}{2}}(B_R(0))}
&\leq \left\| \frac{1}{|x|^\mu} * |u_{\lambda,R}|^{2_\mu^*} \right\|_{L^{\frac{2N}{\mu}}(B_R(0))}
\left\| |u_{\lambda,R}|^{2_\mu^*-2} \right\|_{L^{\frac{2N}{4-\mu}}(B_R(0))} \\
&\leq C \left\| |u_{\lambda,R}|^{2_\mu^*} \right\|_{L^{\frac{2N}{2N-\mu}}(B_R(0))}
\left\| |u_{\lambda,R}|^{2_\mu^*-2} \right\|_{L^{\frac{2N}{4-\mu}}(B_R(0))} \\
&= C \|u_{\lambda,R}\|_{L^{2^*}(B_R(0))}^{2_\mu^*} \|u_{\lambda,R}\|_{L^{2^*}(B_R(0))}^{2_\mu^*-2} \\
&= C \|u_{\lambda,R}\|_{L^{2^*}(B_R(0))}^{2(2_\mu^*-1)}\\
&\leq C.
\end{aligned}
\end{equation}
Moreover, for any sequences $\lambda_n\to +\infty$ and $R_n\to +\infty$,
by Proposition \ref{P4.2}, up to a subsequence, there exists $u \in H^1(\mathbb{R}^N)$ such that
$u_{\lambda_n, R_n}\to u$ in $H^1(\mathbb{R}^N)$.
Together with the Hardy-Littlewood-Sobolev inequality, we have
$$
K_{\lambda_n,R_n} \to K \quad \text{in } L^{\frac{N}{2}}(\mathbb{R}^N),
$$
where $K = \displaystyle\left(\frac{1}{|x|^\mu} * |u|^{2^*_\mu}\right)|u|^{2^*_\mu-2}$.
Therefore, we obtain
$$
\lim_{M\to+\infty}\sup_{n\geq n_0}\big\|K_{\lambda_n,R_n}\chi_{\{K_{\lambda_n,R_n}>M\}}\big\|_{L^{\frac{N}{2}}(\mathbb{R}^N)}=0.
$$
Thus, for any $\varepsilon > 0$, we may choose $M > 0$ sufficiently large such that
$$
\big\|K_{\lambda_n,R_n}\chi_{\{K_{\lambda_n,R_n}>M\}}\big\|_{L^{\frac{N}{2}}(\mathbb{R}^N)} < \varepsilon, \quad n \geq n_0.
$$
Hence, we obtain
\begin{equation}\label{1121}
\begin{aligned}
\int_{B_R(0)} K_{\lambda,R} |\omega_{\lambda,L}|^2 dx
&=\int_{\{K_{\lambda,R}\leq M\}} K_{\lambda,R}|\omega_{\lambda,L}|^2 dx + \int_{\{K_{\lambda,R}> M\}} K_{\lambda,R}|\omega_{\lambda,L}|^2dx\\
&\leq M \int_{B_R(0)} |\omega_{\lambda,L}|^2 dx
+\Big\| K_{\lambda,R} \chi_{\{K_{\lambda,R}>M\}} \Big\|_{L^{\frac{N}{2}}(B_R(0))} \|\omega_{\lambda,L}\|_{L^{2^*}(B_R(0))}^2 \\
&\leq M \int_{B_R(0)} |\omega_{\lambda,L}|^2 dx
+ C\varepsilon \left( \int_{B_R(0)} |\omega_{\lambda,L}|^{2^*} dx \right)^{2/2^*}.
\end{aligned}
\end{equation}
By the Sobolev embedding theorem, we have
\begin{equation}\label{12:44}
\left(\int_{B_R(0)} |\omega_{\lambda,L}|^{2^*} dx\right)^{2/2^*}
\le C \int_{B_R(0)} \big(|\nabla \omega_{\lambda,L}|^2 + |\omega_{\lambda,L}|^2\big) dx.
\end{equation}
From \eqref{20:20}-\eqref{12:44}, we may choose $\varepsilon>0$ sufficiently small such that
\begin{equation}\label{13:14}
\int_{B_R(0)} \big(|\nabla \omega_{\lambda,L}|^2 + |\omega_{\lambda,L}|^2\big) dx
\le C\beta^2 \int_{B_R(0)} \big(1 + |u_{\lambda,R}|^{p-2}\big) |\omega_{\lambda,L}|^2 dx.
\end{equation}
Using H\"{o}lder's inequality, we have
\begin{equation}\label{13:28}
\int_{B_R(0)} |u_{\lambda,R}|^{p-2} |\omega_{\lambda,L}|^2 dx
\le \left(\int_{B_R(0)} |u_{\lambda,R}|^{p} dx\right)^{{(p-2)}/{p}}
\left(\int_{B_R(0)} |\omega_{\lambda,L}|^{p} dx\right)^{{2}/{p}}.
\end{equation}
On the other hand, combining \eqref{12:44}-\eqref{13:28} and letting $L\to+\infty$, by Fatou's lemma we obtain
$$
\left(\int_{B_R(0)} |u_{\lambda,R}|^{2^*\beta} dx\right)^{{2}/{2^*}}
\leq C\beta^2 \left(\int_{B_R(0)} |u_{\lambda,R}|^{p\beta} dx\right)^{{2}/{p}},
$$
so we have
\begin{equation}\label{13:32}
\left(\int_{B_R(0)} |u_{\lambda,R}|^{2^*\beta} dx\right)^{{1}/{2^*\beta}}
\leq C^{1/\beta} \beta^{1/\beta}
\left(\int_{B_R(0)} |u_{\lambda,R}|^{p\beta} dx\right)^{{1}/{p\beta}}.
\end{equation}
Since $\{\Phi_{\lambda,R}(u_{\lambda,R})\}$ is bounded in $\mathbb{R}$ and $u_{\lambda,R}$ is a solution of problem \eqref{3.3}, we know that there exists $C > 0$ such that
$$
\|u_{\lambda,R}\|_{\lambda,R} \leq C, \quad \text{ for } \lambda > 0 \text{ and } R > 0 
\text{ large enough.}
$$
Passing the limits as $\lambda_n \to +\infty$ and $R_n \to +\infty$, we see that $u_{\lambda_n,R_n}$ satisfies the conditions from Proposition \ref{P4.2}, and then $u_{\lambda_n,R_n} \to u$ in $H^1(\mathbb{R}^N)$.
Now, since $2 < p < 2^*$ and $\{\|u_{\lambda_n,R_n}\|_{L^{2^*}(\mathbb{R}^N)}\}$ is bounded in $\mathbb{R}$, a well-known iteration argument(see \cite[Lemma 3.10]{alves2020existence}) and \eqref{13:32} imply that there exists a constant $K_1 > 0$ such that
$$
\|u_{\lambda_n,R_n}\|_{L^\infty(\mathbb{R}^N)} \leq K_1, \quad \forall \ n \in \mathbb{N}.
$$
From the above analysis, it is easy to see that the lemma follows from arguing by contradiction.
\end{proof}

\begin{Lem}\label{L4.4}
Let $\{u_{\lambda,R}\}$ be a family of nontrivial solutions of problem \eqref{3.3} satisfying
$$
\sup_{\lambda>0} \left(\Phi_{\lambda,R}(u_{\lambda,R})\right) < c^*
$$
for $R>0$ sufficiently large. Then there exist $\lambda^*>0$ and $R^*>0$ such that
$$
\|u_{\lambda,R}\|_{L^\infty(B_R(0)\setminus \Omega_\Gamma')} \leq \alpha, \quad \forall \ \lambda\geq \lambda^*,\ R\geq R^*,
$$
where $\alpha = \min\{a,\sqrt{\nu}\}$.
In particular, $u_{\lambda,R}$ is a solution of problem \eqref{3.4} for $\lambda\geq \lambda^*$ and $R\geq R^*$.
\end{Lem}

\begin{proof}
Choose large $R_0 > 0$ such that $\overline{\Omega_\Gamma'} \subset B_{R_0}(0)$
and fix a neighborhood $\mathcal{B}$ of $\partial\Omega_\Gamma'$ such that
$$
\mathcal{B} \subset B_{R_0}(0) \setminus \Omega_\Gamma.
$$
By a standard Moser iteration, as in the proof of Lemma \ref{L4.3}, there exists $C > 0$, independent of $\lambda$ and $R$, such that
$$
\|u_{\lambda,R}\|_{L^\infty(\partial\Omega_\Gamma')} \leq C\|u_{\lambda,R}\|_{L^{2^*}(\mathcal{B})}, \quad \forall \ R \geq R_0.
$$
Fix two sequences
$\lambda_n \to +\infty$ and $R_n \to +\infty$. By Proposition \ref{P4.2}, passing to a subsequence if necessary, we have
$u_{\lambda_n,R_n} \to u$ in $H^1(\mathbb{R}^N)$ and $u = 0$ in $\mathbb{R}^N \setminus \Omega_\Gamma$, and then
$u_{\lambda_n,R_n} \to 0$ in $H^1(B_{R_0}(0) \setminus \Omega_\Gamma)$. Thus, we obtain
$$
\|u_{\lambda_n,R_n}\|_{L^{2^*}(\mathcal{B})} \to 0.
$$
Hence, there exists $n_0 \in \mathbb{N}$ such that
$$
\|u_{\lambda_n,R_n}\|_{L^\infty(\partial\Omega_\Gamma')} \leq \alpha, \quad n \geq n_0.
$$
For $n \geq n_0$, we set $\widetilde{u}_{\lambda_n,R_n}: B_{R_n}(0) \setminus \Omega_\Gamma' \to \mathbb{R}$ given by
$$
\widetilde{u}_{\lambda_n,R_n}(x) = \big(u_{\lambda_n,R_n}(x) - \alpha\big)^+.
$$
Thus,
$\widetilde{u}_{\lambda_n,R_n} \in H_0^1\big(B_{R_n}(0) \setminus \Omega_\Gamma'\big)$.
Our goal is to prove
$\widetilde{u}_{\lambda_n,R_n} = 0$ in $B_{R_n}(0) \setminus \Omega_\Gamma'$,
because this will ensure that
$$
\|u_{\lambda_n,R_n}\|_{L^\infty(B_{R_n}(0)\setminus\Omega_\Gamma')} \leq \alpha.
$$
In fact, extending $\widetilde{u}_{\lambda_n,R_n}=0$ in $\Omega_\Gamma'$ and taking $\widetilde{u}_{\lambda_n,R_n}$ as a test function in \eqref{3.3}, we obtain
$$
\begin{aligned}
&\int_{B_{R_n}(0)\setminus\Omega_\Gamma'} \nabla u_{\lambda_n,R_n} \cdot \nabla \widetilde{u}_{\lambda_n,R_n}dx + \int_{B_{R_n}(0)\setminus\Omega_\Gamma'} \big(\lambda_n V(x)+1+\vartheta\big)u_{\lambda_n,R_n}\widetilde{u}_{\lambda_n,R_n}dx \\
&\leq \frac{2_\mu^*}{2}\int_{B_{R_n}(0)\setminus\Omega_\Gamma'} \left(\frac{1}{|x|^\mu} * G_1\big(x,|u_{\lambda_n,R_n}|^2\big)\right) g_1\big(x,|u_{\lambda_n,R_n}|^2\big)u_{\lambda_n,R_n}\widetilde{u}_{\lambda_n,R_n}dx \\
&\quad + \int_{B_{R_n}(0)\setminus\Omega_\Gamma'} g_2\big(x,u_{\lambda_n,R_n}\big)\widetilde{u}_{\lambda_n,R_n}dx. 
\end{aligned}
$$
Since $\widetilde{u}_{\lambda_n,R_n} = u_{\lambda_n,R_n} - \alpha$ on
$$
\big(B_{R_n}(0)\setminus\Omega_\Gamma'\big)^+ := \big\{x\in B_{R_n}(0)\setminus\Omega_\Gamma': u_{\lambda_n,R_n}(x)>\alpha\big\},
$$
we have
$$
\int_{B_{R_n}(0)\setminus\Omega_\Gamma'} \nabla u_{\lambda_n,R_n}\cdot \nabla \widetilde{u}_{\lambda_n,R_n}dx =\int_{B_{R_n}(0)\setminus\Omega_\Gamma'} |\nabla \widetilde{u}_{\lambda_n,R_n}|^2 dx,
$$
$$
\begin{aligned}
&\int_{B_{R_n}(0)\setminus\Omega_\Gamma'} \big(\lambda_n V(x)+1+\vartheta\big)u_{\lambda_n,R_n}\widetilde{u}_{\lambda_n,R_n}dx\\
&=\int_{\big(B_{R_n}(0)\setminus\Omega_\Gamma'\big)^+} \big(\lambda_n V(x)+1+\vartheta\big)\big(\widetilde{u}_{\lambda_n,R_n}+\alpha\big)\widetilde{u}_{\lambda_n,R_n}dx
\end{aligned}
$$
and
$$
\int_{B_{R_n}(0)\setminus\Omega_\Gamma'} \widetilde{F}_2'(u_{\lambda_n,R_n})\widetilde{u}_{\lambda_n,R_n}dx
=\int_{\big(B_{R_n}(0)\setminus\Omega_\Gamma'\big)^+} \frac{\widetilde{F}_2'(u_{\lambda_n,R_n})}{u_{\lambda_n,R_n}} \big(\widetilde{u}_{\lambda_n,R_n}+\alpha\big)\widetilde{u}_{\lambda_n,R_n}dx.
$$
Arguing as in the proof of Proposition \ref{P4.2} and Lemma \ref{L4.3}, by $(g_5)$ and the Hardy-Littlewood-Sobolev inequality, for $n$ sufficiently large, we have
$$
\begin{aligned}
&\frac{2_\mu^*}{2}\int_{B_{R_n}(0)\setminus\Omega_\Gamma'} \left(\frac{1}{|x|^\mu} * G_1\big(x,|u_{\lambda_n,R_n}|^2\big)\right) g_1\big(x,|u_{\lambda_n,R_n}|^2\big)u_{\lambda_n,R_n}\widetilde{u}_{\lambda_n,R_n}dx\\
&\leq Cb_0 \int_{\big(B_{R_n}(0)\setminus\Omega_\Gamma'\big)^+} \big(\widetilde{u}_{\lambda_n,R_n}+\alpha\big)\widetilde{u}_{\lambda_n,R_n}dx.
\end{aligned}
$$
By the definition of $\widetilde{F}_2'$, we know that
$$
\lambda_n V(x)+1+\vartheta-\frac{\widetilde{F}_2'(u_{\lambda_n,R_n})}{u_{\lambda_n,R_n}}-Cb_0 \geq 1+\vartheta-\ell-Cb_0>0 \quad \text{ in } \big(B_{R_n}(0)\setminus\Omega_\Gamma'\big)^+,
$$
where $\ell>0$ and $b_0>0$ are chosen sufficiently small.
Thus, $\widetilde{u}_{\lambda_n,R_n}=0$ in $\big(B_{R_n}(0)\setminus\Omega_\Gamma'\big)_+$ and $B_{R_n}(0)\setminus\Omega_\Gamma'$.
Similarly, by testing \eqref{3.3} with $(-u_{\lambda_n,R_n}-\alpha)^+$, we obtain
$$
\left(-u_{\lambda_n,R_n}-\alpha\right)^+ = 0.
$$
From the above arguments, there exist $\lambda^*>0$ and $R^*>0$ such that
$$
\|u_{\lambda,R}\|_{L^\infty(B_R(0)\setminus\Omega_\Gamma')}\leq \alpha, \quad \forall \ \lambda\geq \lambda^*,\ R\geq R^*.
$$
The proof is complete.
\end{proof}

\section{Further propositions for $c_\Gamma$}
In this section, without loss of generality, we consider $\Gamma=\{1,\dots,l\}$ with $l\leq k$. Now, let us define $\Phi_\Gamma: H_0^1(\Omega_\Gamma)\to \mathbb{R}$ and $\Phi_{\lambda,\Gamma}: H^1(\Omega_\Gamma')\to \mathbb{R}$ by
$$
\Phi_\Gamma(u) = \frac{1}{2} \int_{\Omega_\Gamma} \left(|\nabla u|^2 + \left(1+\vartheta\right)|u|^2\right) dx 
- \frac{1}{2\cdot{2_{\mu}^*} } \int_{\Omega_\Gamma}\int_{\Omega_\Gamma} \frac{|u(x)|^{2_{\mu}^*}  |u(y)|^{2_{\mu}^*} }{|x-y|^\mu} dxdy -\frac{\vartheta}{2} \int_{\Omega_\Gamma} |u|^2 \log |u|^2 dx
$$
and
$$
\begin{aligned}
\Phi_{\lambda,\Gamma}(u) &= \frac{1}{2} \int_{\Omega_\Gamma'} \left(|\nabla u|^2 + \left(\lambda V(x)+1+\vartheta\right)|u|^2 \right) dx - \frac{1}{2\cdot2_{\mu}^*} \int_{\Omega_\Gamma'}\int_{\Omega_\Gamma'} \frac{|u(x)|^{2_{\mu}^*} |u(y)|^{2_{\mu}^*} }{|x-y|^\mu} dxdy\\
&\quad-\frac{\vartheta}{2} \int_{\Omega_\Gamma'} |u|^2 \log |u|^2 dx.
\end{aligned}
$$
In the following, we denote by $c_\Gamma$ and $c_{\lambda,\Gamma}$ given by
$$
c_\Gamma = \inf_{u\in\mathcal{M}_\Gamma} \Phi_\Gamma(u), \qquad c_{\lambda,\Gamma} = \inf_{u\in\mathcal{M}_\Gamma'} \Phi_{\lambda,\Gamma}(u),
$$
where
$$
\begin{aligned}
&\mathcal{M}_\Gamma = \left\{u \in \mathcal{N}_\Gamma: \Phi_\Gamma'(u)[u_j] = 0, u_j=u|_{\Omega_j}\neq0, j\in\Gamma\right\}\\
&\mathcal{M}_\Gamma' = \left\{u \in \mathcal{N}'_\Gamma: \Phi_{\lambda,\Gamma}'(u)[u_j] = 0, u_j=u|_{\Omega_j'}\neq0, j\in\Gamma\right\}
\end{aligned}
$$
and
$$
\begin{aligned}
&\mathcal{N}_\Gamma = \big\{ u \in H_0^1(\Omega_\Gamma) \setminus \{0\} : \Phi_{\Gamma}'(u)[u] = 0 \big\}\\
&\mathcal{N}'_\Gamma = \big\{ u \in H^1(\Omega_\Gamma') \setminus \{0\} : \Phi_{\lambda,\Gamma}'(u)[u] = 0 \big\}.
\end{aligned}
$$

\begin{Lem}\label{L5.1}
The following results hold.\\
$(i)$~$\mathcal{M}_\Gamma \neq \emptyset;$\\
$(ii)$~for every $u \in \mathcal{M}_\Gamma$, the function
$$
h(t_1,\dots,t_l) = \Phi_\Gamma\left(\sum_{j=1}^l t_j u_j\right), \quad (t_1,\dots,t_l) \in [0,+\infty)^l,
$$
attains its unique global maximum at $(1,\dots,1)$. In particular,
$\Phi_\Gamma\left(\sum\limits_{j=1}^l t_j u_j\right) \leq \Phi_\Gamma(u)$ for $t_j \geq 0$,
and equality holds if and only if
$t_1 = \cdots = t_l = 1;$\\
$(iii)$~$c_\Gamma>0$. Moreover, there exists $\vartheta^*>0$ such that $0<c_\Gamma<c^*$ for all $\vartheta\geq\vartheta^*$.
\end{Lem}

\begin{proof}
$(i)$~For every $i \in \Gamma$, choose $v_i \in C_0^\infty(\Omega_i)$ such that $v_i \geq 0$ and $v_i \not\equiv 0$. We define
$$
\psi(t_1,\dots,t_l) = \Phi_\Gamma\left(\sum_{i=1}^l t_i v_i\right), \quad (t_1,\dots,t_l) \in [0,+\infty)^l.
$$
Set 
$$
a_i :=\int_{\Omega_i} |v_i|^2 dx, \quad  b_i :=\int_{\Omega_i} \big(|\nabla v_i|^2 + (1+\vartheta)|v_i|^2 - \vartheta |v_i|^2 \log|v_i|^2\big) dx,
$$
and
$$
d_{ij} :=\int_{\Omega_i} \int_{\Omega_j} \frac{|v_i(x)|^{2_{\mu}^*} |v_j(y)|^{2_{\mu}^*}}{|x-y|^\mu}dx dy.
$$ 
Thus, we have
$$
\psi(t_1,\dots,t_l) = \frac{1}{2}\sum_{i=1}^l b_i t_i^2 - \frac{\vartheta}{2} \sum_{i=1}^l a_i t_i^2 \log t_i^2 - \frac{1}{2\cdot{2_\mu^*}} \sum_{i,j=1}^l d_{ij} t_i^{2_\mu^*} t_j^{2_\mu^*}.
$$
Since ${2_\mu^*} > 2$ and $d_{ij} > 0$, we have
$\psi(t_1,\dots,t_l) \to -\infty$
as
$|(t_1,\dots,t_l)| \to +\infty$.
For $t_i > 0$ sufficiently small, we obtain
$$
\psi(t_i e_i) = \frac{1}{2} b_i t_i^2 - \frac{\vartheta}{2} a_i t_i^2 \log t_i^2 - \frac{1}{2\cdot{2_\mu^*}} d_{ii} t_i^{2\cdot{2_\mu^*}}> 0,
$$
where $e_i$ denotes the $i$-th coordinate vector of $\mathbb{R}^l$. Together with $\psi(0,\dots,0)=0$, we deduce that $\psi$ attains a positive global maximum at a point
$\tilde{t} = (\tilde{t}_1,\dots,\tilde{t}_l) \in [0,+\infty)^l$.\\
Suppose by contradiction that $\tilde{t}_i = 0$ for some $i \in \Gamma$. Let
$t_{s} = \tilde{t} + s e_i$ for $s > 0$, we have
$$
\frac{\psi(t_s) - \psi(\tilde{t})}{s^2} = \frac{1}{2} b_i - \frac{\vartheta}{2} a_i \log s^2 - \frac{1}{2\cdot 2_\mu^*} d_{ii} s^{2\cdot 2_\mu^*-2} - \frac{1}{2_\mu^*} s^{2_\mu^*-2} \sum_{j\neq i} d_{ij} \tilde{t}_j^{2_\mu^*}.
$$
Since $2_\mu^* > 2$,
we have $\dfrac{\psi(t_s) - \psi(\tilde{t})}{s^2} \to +\infty$ as $s \to 0^+$, which is absurd. Therefore, $\tilde{t}_i > 0$ for $i = 1,\dots,l$.
Thus, $\tilde{t} \in (0,+\infty)^l$ and satisfies
\begin{equation}\label{15:42}
\Phi_\Gamma'\left(\sum_{j=1}^l \tilde{t}_j v_j\right)[\tilde{t}_i v_i] = 0, \quad i = 1,\dots,l.
\end{equation}
Hence,
$\sum\limits_{j=1}^l \tilde{t}_j v_j \in \mathcal{M}_\Gamma$, which implies that $\mathcal{M}_\Gamma \neq \emptyset$.\\
$(ii)$~For any $u\in \mathcal{M}_{\Gamma}$, we have $u=\sum\limits_{j=1}^{l}u_j$, where $u_j=u\big|_{\Omega_j}\not\equiv 0$. Let us define
$$
A_i := \int_{\Omega_i} |u_i|^2 dx, \quad
D_{ij} := \int_{\Omega_i}\int_{\Omega_j} \frac{|u_i(x)|^{2_\mu^*} |u_j(y)|^{2_\mu^*}}{|x-y|^\mu} dxdy, \quad i,j \in \Gamma.
$$
Clearly, $A_i > 0$ and $D_{ij} = D_{ji} > 0$.
Since $u \in \mathcal{M}_\Gamma$, we have $\Phi_\Gamma'(u)[u_i] = 0$ for $i\in \Gamma$, that is,
$$
\int_{\Omega_i} \big(|\nabla u_i|^2 + |u_i|^2\big) dx
- \vartheta \int_{\Omega_i} |u_i|^2 \log|u_i|^2 dx - \sum_{j=1}^l D_{ij}=0.
$$
Thus, we have
\begin{equation}\label{5.3}
\int_{\Omega_i} \big(|\nabla u_i|^2 + (1+\vartheta)|u_i|^2 - \vartheta |u_i|^2 \log|u_i|^2\big) dx
=\vartheta A_i + \sum_{j=1}^l D_{ij}.
\end{equation}
Since $\operatorname{supp}u_i \cap \operatorname{supp}u_j=\emptyset$ for $i\neq j$, we obtain
$$
\begin{aligned}
h(t_1,\dots,t_l) &= \frac{1}{2}\sum_{i=1}^l t_i^2 \int_{\Omega_i} \big(|\nabla u_i|^2 + (1+\vartheta)|u_i|^2\big) dx - \frac{\vartheta}{2} \sum_{i=1}^l t_i^2 \int_{\Omega_i} |u_i|^2 \log\big(t_i^2 |u_i|^2\big) dx \\
&\qquad - \frac{1}{2\cdot{2_\mu^*}} \sum_{i,j=1}^l t_i^{2_\mu^*} t_j^{2_\mu^*} D_{ij}.
\end{aligned}
$$
Using \eqref{5.3}, we deduce that
\begin{equation}\label{5.4}
h(t_1,\dots,t_l) = \frac{\vartheta}{2}\sum_{i=1}^l A_i t_i^2 +\frac{1}{2} \sum_{i,j=1}^l D_{ij} t_i^2 - \frac{\vartheta}{2} \sum_{i=1}^l A_i t_i^2 \log t_i^2 - \frac{1}{2\cdot{2_\mu^*}} \sum_{i,j=1}^l D_{ij} t_i^{2_\mu^*} t_j^{2_\mu^*}.
\end{equation}
In particular, we get
\begin{equation}\label{5.5}
h(1,\dots,1) = \frac{\vartheta}{2} \sum_{i=1}^l A_i + \frac{{2_\mu^*}-1}{2\cdot{2_\mu^*}} \sum_{i,j=1}^l D_{ij}.
\end{equation}
For $t=(t_1,\dots,t_l) \in [0,+\infty)^l$, let
$$
s_i = t_i^2, \quad z_i = t_i^{2_\mu^*} = s_i^{{2_\mu^*}/2}, \quad D = (D_{ij})_{l\times l}, \quad z = (z_1,\dots,z_l)^T, \quad \mathbf{1} = (1,\dots,1)^T.
$$
We now show that $D$ is positive semidefinite. For any $\xi = (\xi_1,\dots,\xi_l) \in \mathbb{R}^l$, set
$$
f_\xi = \sum_{i=1}^l \xi_i |u_i|^{2_{\mu}^*}.
$$
From the positive definiteness property of the Riesz potential kernel, we obtain
$$
\xi^T D \xi = \int_{\mathbb{R}^N}\int_{\mathbb{R}^N} \frac{f_\xi(x) f_\xi(y)}{|x-y|^\mu} dx dy \geq 0.
$$
By \eqref{5.4} and \eqref{5.5}, we have
\begin{equation}\label{22.19:05}
h(t)-h(\mathbf{1})
= \frac{1}{2} \sum_{i,j=1}^l D_{ij}(s_i - 1)- \frac{\vartheta}{2} \sum_{i=1}^l A_i\left(s_i \log s_i - s_i + 1\right)- \frac{1}{2\cdot{2_\mu^*}}\left(z^T D z - \mathbf{1}^T D \mathbf{1}\right).
\end{equation}
Since $D$ is positive semidefinite, we obtain
$$
z^T D z-\mathbf{1}^T D \mathbf{1}=(z-\mathbf{1})^T D (z-\mathbf{1})+2\mathbf{1}^T D (z-\mathbf{1}) \geq 2\sum_{i,j=1}^l D_{ij}(z_i-1).
$$
In view of $2_\mu^*/2 > 1$, from the convexity of the function
$s \mapsto s^{2_\mu^*/2}$, it follows that
$$
2(z_i - 1) \geq 2_\mu^*(s_i - 1).
$$
Therefore, we have
\begin{equation}\label{22.19:07}
z^T D z - \mathbf{1}^T D \mathbf{1} \geq 2_\mu^* \sum_{i,j=1}^l D_{ij}(s_i - 1).
\end{equation}
Substituting \eqref{22.19:07} into \eqref{22.19:05}, we obtain
$$
\begin{aligned}
h(t)-h(\mathbf{1})&\leq \frac{1}{2}\sum_{i,j=1}^l D_{ij}(s_i-1) -\frac{\vartheta}{2}\sum_{i=1}^l A_i(s_i\log s_i - s_i + 1) -\frac{1}{2}\sum_{i,j=1}^l D_{ij}(s_i-1) \\
&= -\frac{\vartheta}{2}\sum_{i=1}^l A_i(s_i\log s_i - s_i + 1).
\end{aligned}
$$
Notice that $s\log s - s + 1 \geq 0$ for $s \geq 0$ and $A_i > 0$ for all $i \in \Gamma$, we obtain
\begin{equation}\label{5.6}
h(t)-h(\mathbf{1})\leq-\frac{\vartheta}{2}\sum_{i=1}^l A_i(s_i\log s_i - s_i + 1) \leq 0,
\end{equation}
and equality in \eqref{5.6} holds if and only if
$s_1 = \cdots = s_l = 1$,
which implies that
$t_1 = \cdots = t_l = 1$.
Hence, we have
$$
\Phi_\Gamma\left(\sum_{j=1}^l t_j u_j\right) \leq \Phi_\Gamma(u), \quad t_j \geq 0.
$$
$(iii)$~In view of $(ii)$, we have $\Phi_\Gamma'(u)[u] = \sum\limits_{i=1}^l \Phi_\Gamma'(u)[u_i] = 0$ where $u = \sum\limits_{i=1}^l u_i\in \mathcal{M}_\Gamma$.
By the definition of $\Phi_{\Gamma}$, we obtain
\begin{equation}\label{5.8}
\Phi_\Gamma(u) = \Phi_\Gamma(u) - \frac{1}{2} \Phi_\Gamma'(u)[u] 
= \frac{\vartheta}{2} \int_{\Omega_\Gamma} |u|^2 dx + \frac{{2_\mu^*}-1}{2\cdot{2_\mu^*}} \int_{\Omega_\Gamma}\int_{\Omega_\Gamma} \frac{|u(x)|^{2_\mu^*} |u(y)|^{2_\mu^*}}{|x-y|^\mu} dx dy,
\end{equation}
which implies that $c_\Gamma=\inf\limits_{u\in\mathcal{M}_\Gamma} \Phi_\Gamma(u)\geq 0$. \\
We now prove that $c_\Gamma > 0$. Suppose by contradiction that $c_\Gamma = 0$, then there exists a sequence $\{u_n\} \subset \mathcal{M}_\Gamma$ such that
$\Phi_\Gamma(u_n) \to 0$ as $n\to \infty$. Together with \eqref{5.8}, we deduce that
\begin{equation}\label{5.9}
\int_{\Omega_\Gamma} |u_n|^2 dx \to 0
\quad \text{and} \quad
\int_{\Omega_\Gamma}\int_{\Omega_\Gamma} \frac{|u_n(x)|^{2_\mu^*} |u_n(y)|^{2_\mu^*}}{|x-y|^\mu} dx dy \to 0 \quad \text{ as } n\to\infty.
\end{equation}
Choose $q$ such that $2 < q < \displaystyle\min\left\{2^*, 2+\frac{4}{N}\right\}$ and let $\displaystyle\theta = \frac{N(q-2)}{2}$. It follows from \eqref{2.5}, the Gagliardo-Nirenberg and Young's inequalities that
\begin{equation}\label{5.10}
\vartheta\int_{\Omega_\Gamma} |u_n|^2 \log|u_n|^2 dx \leq C\|u_n\|_{L^q(\Omega_\Gamma)}^q \leq C \|\nabla u_n\|_2^{\frac{N(q-2)}{2}} \|u_n\|_2^{q-\frac{N(q-2)}{2}}\leq \frac{1}{2} \|\nabla u_n\|_2^2 + C\|u_n\|_2^{\frac{2(q-\theta)}{2-\theta}}.
\end{equation}
On the other hand, since $u_n \in \mathcal{M}_\Gamma$, we have
\begin{equation}\label{5.11}
\|\nabla u_n\|_2^2 + \|u_n\|_2^2 = \vartheta\int_{\Omega_\Gamma} |u_n|^2 \log|u_n|^2 dx + \int_{\Omega_\Gamma}\int_{\Omega_\Gamma} \frac{|u_n(x)|^{2_\mu^*} |u_n(y)|^{2_\mu^*}}{|x-y|^\mu} dxdy.
\end{equation}
Combining \eqref{5.9}-\eqref{5.11}, we obtain
\begin{equation}\label{5.12}
\frac{1}{2}\|\nabla u_n\|_2^2 + \|u_n\|_2^2 \leq C\|u_n\|_2^{\frac{2(q-\theta)}{2-\theta}} 
+ \int_{\Omega_\Gamma}\int_{\Omega_\Gamma} \frac{|u_n(x)|^{2_\mu^*} |u_n(y)|^{2_\mu^*}}{|x-y|^\mu} dx dy
\to 0 \quad \text{ as } n\to\infty.
\end{equation}
Thus, $u_n \to 0$ in $H_0^1(\Omega_\Gamma)$. 
However, by \eqref{5.11}, the Sobolev embedding theorem, the Hardy-Littlewood-Sobolev inequality, we have
\begin{equation}\label{5.13}
\begin{aligned}
\|u_n\|_{H_0^1(\Omega_\Gamma)}^2
&\leq C\|u_n\|_{L^q(\Omega_\Gamma)}^q + \int_{\Omega_\Gamma}\int_{\Omega_\Gamma} \frac{|u_n(x)|^{2_\mu^*} |u_n(y)|^{2_\mu^*}}{|x-y|^\mu} dx dy \\
&\leq C\|u_n\|_{H_0^1(\Omega_\Gamma)}^q + C\|u_n\|_{H_0^1(\Omega_\Gamma)}^{2\cdot{2_\mu^*}}.
\end{aligned}
\end{equation}
Since $q > 2$, $2\cdot2_{\mu}^* > 2$, and $u_n \not\equiv 0$, it follows from \eqref{5.13} that there exists a constant $\rho_0 > 0$ independent of $n$ such that
$$
\|u_n\|_{H_0^1(\Omega_\Gamma)} \geq \rho_0, \quad \text{ for } n\in\mathbb{N}.
$$ 
This is a contradiction. Hence, $c_\Gamma > 0.$\\
It remains to show $c_\Gamma < c^*$ for $\vartheta$ large enough. By Lemma \ref{L1125}, there exists $\vartheta^*>0$ such that for all $\vartheta\geq\vartheta^*$ and $j\in\Gamma$, we may choose $\varphi_{\vartheta,j}\in H_0^1(\Omega_j)\setminus\{0\}$ satisfying
$$
\max_{t\geq0}\Phi_{\{j\}}(t\varphi_{\vartheta,j})<\frac{1}{k+1}c^*,
$$
where $\Phi_{\{i\}} = \Phi_\Gamma \big|_{H_0^1(\Omega_i)}$. By $(i)$, there exist $t_1,\dots,t_l>0$ such that
$\displaystyle\sum_{j=1}^l t_j\varphi_{\vartheta,j}\in\mathcal{M}_\Gamma$.
Hence, we have
$$
c_\Gamma \leq \Phi_\Gamma\left(\sum_{j=1}^l t_j\varphi_{\vartheta,j}\right) \leq \sum_{j=1}^l \Phi_j(t_j\varphi_{\vartheta,j}) \leq \sum_{j=1}^l \max_{t\ge0}\Phi_j(t\varphi_{\vartheta,j}) < \frac{l}{k+1}c^*< c^*.
$$
Thus, $0<c_\Gamma<c^*$ for all $\vartheta\geq\vartheta^*$. The proof is complete.
\end{proof}

\begin{Lem}\label{L5.2}
There exists a nontrivial function $w_{\Gamma}\in \mathcal{M}_{\Gamma}$ such that
$$
\Phi_{\Gamma}(w_{\Gamma})=c_{\Gamma}
\quad \text{and} \quad
\Phi'_{\Gamma}(w_{\Gamma})=0.
$$
\end{Lem}

\begin{proof}
From Lemma \ref{L5.1}, we know that $\mathcal{M}_\Gamma \neq \emptyset$ and
$c_\Gamma = \inf\limits_{u\in\mathcal{M}_\Gamma} \Phi_\Gamma(u) > 0$.
We first claim that
\begin{equation}\label{5.14}
c_\Gamma < c_{\Gamma_0} + (l - |{\Gamma_0}|)c^*, \quad \forall \ {\Gamma_0} \subsetneq \Gamma,
\end{equation}
where $|\Gamma_0|$ denotes the cardinality of $\Gamma_0$. 
If ${\Gamma_0} \neq \emptyset$, for any $\varepsilon>0$, choose $u=\sum\limits_{j\in \Gamma_0} u_j \in \mathcal{M}_{\Gamma_0}$ such that
$$
\Phi_{\Gamma_0}(u) < c_{\Gamma_0}+ \varepsilon.
$$
For each $i \in \Gamma \setminus {\Gamma_0}$, by the proof of Lemma \ref{L3.6}, there exists $z_i \in H_0^1(\Omega_i) \setminus \{0\}$ such that
$$
\max\limits_{t\geq 0} \Phi_{\{i\}}(t z_i) < c^*.
$$
Since $\Gamma \setminus {\Gamma_0}$ is finite, for some $\delta > 0$, we have
\begin{equation}\label{5.15}
\max_{t\geq 0} \Phi_{\{i\}}(t z_i) \leq c^* - \delta, \quad \forall \ i \in \Gamma \setminus {\Gamma_0}.
\end{equation}
For $t_i \geq 0$, by Lemma \ref{L5.1}$(ii)$, we obtain
\begin{equation}\label{5.16}
\begin{aligned}
\Phi_\Gamma\left(\sum_{j\in {\Gamma_0}} t_j u_j + \sum_{i\in \Gamma\setminus {\Gamma_0}} t_i z_i\right)
&\leq \Phi_{\Gamma_0}\left(\sum_{j\in {\Gamma_0}} t_j u_j\right) + \sum_{i\in \Gamma\setminus {\Gamma_0}} \Phi_{\{i\}}(t_i z_i) \\
&< c_{\Gamma_0} + \varepsilon + (l - |{\Gamma_0}|)(c^* - \delta).
\end{aligned}
\end{equation}
Arguing as in Lemma \ref{L5.1}$(i)$, there exists $t_1,\dots,t_l > 0$ such that
$$
\sum_{j\in {\Gamma_0}} t_j u_j + \sum_{i\in \Gamma\setminus {\Gamma_0}} t_i z_i \in \mathcal{M}_\Gamma.
$$
By \eqref{5.16} and choosing $\varepsilon>0$ such that $0<\varepsilon < (l - |{\Gamma_0}|)\delta$, we conclude that
$c_\Gamma < c_{\Gamma_0} + (l - |{\Gamma_0}|)c^*$.
The case ${\Gamma_0} = \emptyset$ can be proved similarly. Thus, \eqref{5.14} holds.\\
Next, let $\{u_n\} \subset \mathcal{M}_\Gamma$ be a minimizing sequence such that $\Phi_\Gamma(u_n) \to c_\Gamma$.
Arguing as in the proof of Lemma \ref{L5.1}$(iii)$, there exists $\rho > 0$ such that
\begin{equation}\label{5.17}
\|u_{n,j}\|_{H_0^1(\Omega_j)} \geq \rho, \quad j \in \Gamma. 
\end{equation}
Together with Lemma \ref{L5.1}$(ii)$ and Ekeland's variational principle, we may assume that
\begin{equation}\label{5.18}
\Phi_\Gamma'(u_n) \to 0 \quad \text{ in } \big(H_0^1(\Omega_\Gamma)\big)^*
\end{equation}
as $n\to \infty$. Since $\{u_n\}$ is bounded in $H_0^1(\Omega_\Gamma)$, passing to a subsequence, there exists $u \in H_0^1(\Omega_\Gamma)$ such that
\begin{equation}\label{5.19}
u_n \rightharpoonup u \ \text{ in } H_0^1(\Omega_\Gamma), \quad
u_n \to u \ \text{ in } L^q(\Omega_\Gamma),\ 2 \leq q < 2^*,\quad 
u_n(x) \to u(x) \ \text{ a.e. in } \Omega_\Gamma. 
\end{equation}
Passing to the limit in \eqref{5.18}, we obtain 
$\Phi_\Gamma'(u) = 0$.
Set $v_n = u_n - u$. By Lemma \ref{L2.4}, we have
\begin{equation}\label{5.20}
\Phi_\Gamma(u_n) = \Phi_\Gamma(u) + \frac{1}{2} \sum_{j=1}^l \int_{\Omega_j} |\nabla v_{n,j}|^2 dx - \frac{1}{2\cdot{2_{\mu}^*}} \sum_{j=1}^l\int_{\Omega_j}\int_{\Omega_j} \frac{|v_{n,j}(x)|^{2_\mu^*} |v_{n,j}(y)|^{2_\mu^*}}{|x-y|^\mu} dxdy + o_n(1),
\end{equation}
where $v_{n,j} := v_n\big|_{\Omega_j}$. Similarly, using
$\Phi_\Gamma'(u_n)\big[u_{n,j}\big] = 0$
and $\Phi_\Gamma'(u)\big[u_{j}\big] = 0$, we obtain
\begin{equation}\label{5.21}
\int_{\Omega_j} |\nabla v_{n,j}|^2 dx = \int_{\Omega_j}\int_{\Omega_j} \frac{|v_{n,j}(x)|^{2_\mu^*} |v_{n,j}(y)|^{2_\mu^*}}{|x-y|^\mu} dxdy + o_n(1).
\end{equation}
Passing to a subsequence, we may assume that
$$
\int_{\Omega_j}\int_{\Omega_j} \frac{|v_{n,j}(x)|^{2_\mu^*} |v_{n,j}(y)|^{2_\mu^*}}{|x-y|^\mu} dxdy \to b_j \geq 0.
$$
By the definition of $S_{H,L}$ and \eqref{5.21}, we have $S_{H,L} b_j^{1/{2_{\mu}^*}} \leq b_j$. Therefore, we deduce that
\begin{equation}\label{5.22}
b_j = 0 \quad \text{ or } \quad b_j \geq S_{H,L}^{\frac{2N-\mu}{N+2-\mu}}. 
\end{equation}
Combining \eqref{5.20} and \eqref{5.21}, we obtain
\begin{equation}\label{5.23}
c_\Gamma = \Phi_\Gamma(u) + \frac{{2_{\mu}^*}-1}{2\cdot2_{\mu}^*}\sum_{j=1}^l b_j. 
\end{equation}
We next show that
$u_j \neq 0$ for every $j\in \Gamma$.
Otherwise, let
$$
\Gamma_0= \{j\in \Gamma: u_j \neq 0\} \subsetneq \Gamma.
$$
If  $\Gamma_0 \neq \emptyset$, since $\Phi_\Gamma'(u) = 0$, we have $u \in \mathcal{M}_{\Gamma_0}$. Hence, we obtain
$$
\Phi_\Gamma(u) = \Phi_{\Gamma_0}(u) \geq c_{\Gamma_0}.
$$
The same conclusion holds for ${\Gamma_0} = \emptyset$.
For each $j \in \Gamma \setminus {\Gamma_0}$, we obtain $u_j = 0$. Thus, by \eqref{5.17} and \eqref{5.21}, we have $b_j > 0$.
It follows from \eqref{5.22} that
$$
b_j \geq S_{H,L}^{\frac{2N-\mu}{N+2-\mu}}, \quad j \in \Gamma \setminus \Gamma_0.
$$
Therefore, by \eqref{5.23}, we have
$$
c_\Gamma \geq c_{\Gamma_0} + \frac{{2_{\mu}^*}-1}{2\cdot2_{\mu}^*}\sum_{j\in \Gamma\setminus \Gamma_0} b_j \geq c_{\Gamma_0} + (l - |\Gamma_0|)c^*,
$$
which contradicts \eqref{5.14}. Thus, $u_j \neq 0$ for $j\in \Gamma$.
Since $\Phi_\Gamma'(u) = 0$, we have $u \in \mathcal{M}_\Gamma$. Hence, $\Phi_\Gamma(u) \geq c_\Gamma$.
On the other hand, from \eqref{5.23}, we obtain
$$
c_\Gamma = \Phi_\Gamma(u) + \frac{{2_{\mu}^*}-1}{2\cdot{2_{\mu}^*}}\sum_{j=1}^l b_j \geq c_\Gamma + \frac{{2_{\mu}^*}-1}{2\cdot{2_{\mu}^*}}\sum_{j=1}^l b_j.
$$
Thus,
$b_j = 0$ for $j\in\Gamma$.
Moreover, it follows from \eqref{5.21} that $u_n \to u$ in $H_0^1(\Omega_\Gamma)$
and $\Phi_\Gamma(u) = c_\Gamma$.
Setting $w_\Gamma = u$, we conclude that
$$
\Phi_\Gamma(w_\Gamma) = c_\Gamma,\quad \Phi_\Gamma'(w_\Gamma) = 0,\quad w_\Gamma|_{\Omega_j} \neq 0,\ j\in \Gamma.
$$
The proof is complete.
\end{proof}

By establishing a suitable compactness threshold in $H^1(\Omega_\Gamma)$ and using the nondegeneracy of the componentwise Nehari constraints, we can adapt the above arguments to obtain the following corollary.

\begin{Cor}\label{C5.3}
For all sufficiently large $\vartheta$ and every $\lambda>0$, the conclusions of Lemma $\ref{L5.1}$ and Lemma $\ref{L5.2}$ hold for $\Phi_{\lambda,\Gamma}$, with $\mathcal{M}_\Gamma$ and $c_\Gamma$ replaced by $\mathcal{M}_\Gamma'$ and $c_{\lambda,\Gamma}$, respectively.
\end{Cor}

\begin{Lem}\label{L5.4}
The following assertions hold.\\
$(i)$~$0 < c_{\lambda,\Gamma} \leq c_{\Gamma}$ for any $\lambda>0;$\\
$(ii)$~$c_{\lambda,\Gamma} \to c_{\Gamma}$ as $\lambda \to \infty$.
\end{Lem}

\begin{proof}
$(i)$~By Corollary \ref{C5.3}, for every $\lambda > 0$, there exists $w_{\lambda,\Gamma} \in \mathcal{M}_\Gamma'$ such that
$$
\Phi_{\lambda,\Gamma}(w_{\lambda,\Gamma}) = c_{\lambda,\Gamma}
\quad\text{and}\quad 
\Phi_{\lambda,\Gamma}'(w_{\lambda,\Gamma}) = 0.
$$
Since $H_0^1(\Omega_\Gamma) \hookrightarrow H^1(\Omega_\Gamma')$
and $V = 0$ in $\Omega_\Gamma$, we have
$\Phi_{\lambda,\Gamma}(u) = \Phi_\Gamma(u)$ for every $u \in H_0^1(\Omega_\Gamma)$.
Taking the least energy solution $w_\Gamma$ obtained in Lemma \ref{L5.2}, we obtain
$$
0 < c_{\lambda,\Gamma} \le \Phi_{\lambda,\Gamma}(w_\Gamma) = \Phi_\Gamma(w_\Gamma) = c_\Gamma.
$$
Thus, $(i)$ holds.\\
$(ii)$~Let $\lambda_n\to +\infty$ and $w_{\lambda_n,\Gamma}$ be given by Corollary \ref{C5.3}. Since
$$
\Phi_{\lambda_n,\Gamma}(w_{\lambda_n,\Gamma}) = c_{\lambda_n,\Gamma} \leq c_\Gamma \quad \text{and} \quad \Phi_{\lambda_n,\Gamma}'(w_{\lambda_n,\Gamma}) = 0,
$$
arguing as in Proposition \ref{P4.2}, up to a subsequence, there exists $w \in H_0^1(\Omega_\Gamma)$ such that
$$
w_{\lambda_n,\Gamma} \to w \ \text{ in } H^1(\Omega_\Gamma')
\qquad \text{and} \qquad
\Phi_\Gamma'(w) = 0.
$$
Following the proof of Lemma \ref{L5.2}, we have
$w|_{\Omega_j} \neq 0$ for $j\in \Gamma$.
Thus, $w\in \mathcal{M}_\Gamma$, it follows that
$$
c_\Gamma \leq \Phi_\Gamma(w) = \lim_{n\to\infty}\Phi_{\lambda_n,\Gamma}(w_{\lambda_n,\Gamma}) = \lim_{n\to\infty} c_{\lambda_n,\Gamma} \leq c_\Gamma.
$$
Hence, $\lim\limits_{n\to\infty} c_{\lambda_n,\Gamma} = c_\Gamma$.
Since $\{\lambda_n\}$ is arbitrary, we obtain $c_{\lambda,\Gamma} \to c_\Gamma$ as $\lambda \to +\infty$.
\end{proof}

In what follows, let $w_\Gamma$ be the least energy solution obtained in Lemma \ref{L5.2} and set
$$
w_\Gamma = \sum_{j=1}^l w_j,\quad w_j = w_\Gamma|_{\Omega_j}.
$$
By Lemma \ref{L5.1}$(ii)$, we may choose $0 < \rho < 1 < T$ such that
\begin{equation}\label{5.24}
\Phi_\Gamma'\left(\sum_{j\neq i} t_j w_j + \rho w_i\right)[\rho w_i] > 0,\quad t_j \in \left[\rho,T\right],\ j \neq i
\end{equation}
and
\begin{equation}\label{5.25}
\Phi_\Gamma'\left(\sum_{j\neq i} t_j w_j + T w_i\right)[T w_i] < 0,\quad t_j \in \left[\rho,T\right],\ j \neq i,
\end{equation}
for every $i = 1,\dots,l$. Moreover,
\begin{equation}\label{5.26}
\Phi_\Gamma\left(\sum_{j=1}^l t_j w_j\right) \leq \Phi_\Gamma(w_\Gamma) = c_\Gamma,\quad (t_1,\dots,t_l) \in [\rho,T]^l,
\end{equation}
and equality holds if and only if $(t_1,\dots,t_l) = (1,\dots,1)$.
In particular,
\begin{equation}\label{5.27}
\Phi_\Gamma\left(\sum_{j=1}^l t_j w_j\right) < c_\Gamma,\quad (t_1,\dots,t_l)\in \partial[\rho,T]^l.
\end{equation}
Using the above inequalities and motivated by \cite{AlvesNobregaWang2016}, we can define
\begin{equation}\label{5.28}
\gamma_0(t_1,\dots,t_l)(x) = \sum_{j=1}^l t_j w_j(x) \in H_0^1(\Omega_\Gamma), \quad \forall \ (t_1,\dots,t_l)\in [\rho,T]^l.
\end{equation}
and denote by $\Lambda$ the class of paths $\gamma\in C\left([\rho,T]^l, E_{\lambda,R}\setminus\{0\}\right)$ satisfying the following conditions:\\
$(a)$~$\gamma = \gamma_0 \text{ on } \partial [\rho, T]^l;$\\
$(b)$~for every  $u \in \gamma([\rho, T]^l)$, there holds
\begin{equation}\label{11291730}
\begin{aligned}
&\frac{1}{2} \int_{B_R(0)\setminus \Omega_\Gamma'} \big(|\nabla u|^2 + (\lambda V(x)+1+\vartheta)|u|^2\big)dx- \frac{2^*_\mu}{4} \int_{B_R(0)\setminus \Omega_\Gamma'} \left(\frac{1}{|x|^\mu} * G_1(x,|u|^2)\right) G_1(x,|u|^2)dx\\
&+ \vartheta \int_{B_R(0)\setminus \Omega_\Gamma'} F_1(u)dx - \int_{B_R(0)\setminus \Omega_\Gamma'} G_2(x,u)dx \geq 0.
\end{aligned}
\end{equation}
Since $\gamma_0\in \Lambda$, we know that $\Lambda\neq \emptyset$. And by $(i)$ for the path $\gamma$ and \eqref{5.27}, we have
\begin{equation}\label{5.29}
\Phi_{\lambda,R}\big(\gamma(t_1,\dots,t_l)\big) < c_\Gamma,\quad \forall \ (t_1,\dots,t_l)\in \partial [\rho,T]^l,\ \forall \ \gamma\in \Lambda.
\end{equation}

\begin{Lem}\label{L5.5}
For any $\gamma \in \Lambda$, there exists $(t_1,\dots,t_l) \in [\rho,T]^l$ such that
$$
\Phi_{\lambda,\Gamma}'\big(\gamma(t_1,\dots,t_l)\big)\big[\gamma_j(t_1,\dots,t_l)\big] = 0,
$$
where $\gamma_j(t_1,\dots,t_l) = \gamma(t_1,\dots,t_l)\big|_{\Omega_j'},\ j\in \Gamma$.
\end{Lem}

\begin{proof}
Since $2_{\mu}^*>2$ and $\gamma=\gamma_0$ on $\partial[\rho,T]^l$, by using of \eqref{5.24} and \eqref{5.25}, we see that the result follows by Miranda's theorem (see \cite{miranda1941osservazione}).
\end{proof}

\section{A special solution for the auxiliary problem}
In this section, we are ready to find nontrivial solutions $u_{\lambda,R}$ for $\lambda, R$ large enough. Letting $R\to\infty$ for fixed $\lambda$ gives solutions \(u_\lambda\) of problem \eqref{1.1}, which converge as $\lambda\to\infty$ to a least energy solution of problem \eqref{1107} among those nontrivial on each $\Omega_j$, $j\in\Gamma$. To this end, we will prove two propositions which, together with the compactness results of Section $4$, will help us to show the main result in
Theorem \ref{T1.1}.
Hereafter, we denote by
$$
\Theta = \left\{u \in E_{\lambda,R}: \|u\|_{\lambda,\Omega_j'} > \frac{\rho\tau}{2},\ \forall \ j \in \Gamma\right\},
$$
where $\rho$ was fixed in \eqref{5.24} and $\tau$ is a positive constant such that
$$
\int_{\Omega_j} \big(|\nabla u|^2 + |u|^2\big) dx > \tau^2, \quad \forall\, u \in \Upsilon_\Gamma=\{u \in \mathcal{M}_\Gamma: \Phi_\Gamma(u) = c_\Gamma\} \text{ and }\forall \ j \in \Gamma.
$$
Furthermore, we denote the set
$$
\Phi_{\lambda,R}^{c_\Gamma} = \left\{u \in E_{\lambda,R}: \Phi_{\lambda,R}(u) \leq c_\Gamma\right\}.
$$
Fixing $\displaystyle\kappa = \frac{\rho\tau}{8}$ and for $\zeta > 0$ small enough, we define
$$
A_{\lambda,R}^{\zeta} = \left\{u \in \Theta_{2\kappa}: \|u\|_{\lambda,B_R(0)\setminus \Omega_\Gamma'}^2 \leq \zeta,\ \big|\Phi_{\lambda,R}(u) - c_\Gamma\big| \leq \zeta\right\},
$$
where $\displaystyle\Theta_{2\kappa}=\left\{u\in E_{\lambda,R}: \dist (u,\Theta)<2\kappa\right\}$.

By $(f_1)$, the Hardy-Littlewood-Sobolev inequality and the Sobolev embedding theorem, for every $u\in E_{\lambda,R}$ with $\|u\|_{\lambda,R}\leq C_0$, we have
$$
\begin{aligned}
&\frac{1}{2}\int_{B_R(0)\setminus \Omega_\Gamma'} \big(|\nabla u|^2 + (\lambda V(x)+1+\vartheta)|u|^2\big)dx +\int_{B_R(0)\setminus \Omega_\Gamma'} \big(\vartheta F_1(u)-G_2(x,u)\big)dx \\
&\quad-\frac{2_\mu^*}{4}\int_{B_R(0)\setminus \Omega_\Gamma'} \left(\frac{1}{|x|^\mu} * G_1(x,|u|^2)\right)G_1(x,|u|^2)dx \\
&\geq \frac{1-\ell}{2}\|u\|_{\lambda,B_R(0)\setminus \Omega_\Gamma'}^2 - C C_0^{2_\mu^*}\|u\|_{\lambda,B_R(0)\setminus \Omega_\Gamma'}^{2_\mu^*},
\end{aligned}
$$
where $C>0$ is independent of $\lambda$ and $R$. Since $2_\mu^*>2$, for each $C_0>0$, there exits $\zeta_0=\zeta_0(C_0)>0$ sufficiently small, independently of $\lambda$ and $R$, such that
$$
C C_0^{2_\mu^*}(2\zeta_0)^{{(2_\mu^*-2)}/{2}} \leq \frac{1-\ell}{2}.
$$
Thus, the condition $(b)$ holds whenever $\|u\|_{\lambda,R} \leq C_0$ and $\|u\|_{\lambda,B_R(0)\setminus\Omega_\Gamma'}^2 \leq 2\zeta_0$.

In the sequel, let
$$
\zeta_1 = \min_{(t_1,\dots,t_l)\in\partial[\rho,T]^l}\left|c_\Gamma - \Phi_\Gamma\big(\gamma_0(t_1,\dots,t_l)\big)\right|> 0.
$$
Since $\Upsilon_\Gamma$ is bounded in $H_0^1(\Omega_\Gamma)$, we choose $\varrho > 0$ sufficiently large such that
$$
T\sup_{u\in\Upsilon_\Gamma} \left(\int_{\Omega_\Gamma} \big(|\nabla u|^2 + (1+\vartheta)|u|^2\big)dx\right)^{1/2} < \varrho,
$$
where $T>0$ was fixed in \eqref{5.25}.
Moreover, taking $C_0 = 2\varrho + 1$, we choose $\zeta_0 > 0$ sufficiently small such that $2\zeta_0 < c_\Gamma$, and define
$$
\zeta^* = \min\left\{ \frac{\zeta_1}{2},\kappa,\zeta_0 \right\},
$$
where $\kappa = \displaystyle\frac{\rho\tau}{8}$ was given before.
For each $s > 0$, $B_{\lambda,R}^s$ denote the set
$$
B_{\lambda,R}^s = \big\{u \in E_{\lambda,R}: \|u\|_{\lambda,R} \leq s\big\}.
$$

\begin{Prop}\label{P6.1}
For each $\zeta>0$, there exist $\Lambda_*>0$, $R_*>0$ large enough and $\sigma_0>0$, with $\sigma_0$ independent of $\lambda$ and $R$, such that
$$
\|\Phi_{\lambda,R}'(u)\|_{\lambda,R}^* \geq \sigma_0, \quad \forall \ \lambda\geq \Lambda_*,\  R\geq R_*, \ u \in \left((A_{\lambda,R}^{2\zeta} \cap B_{\lambda,R}^{2\varrho+1})
\setminus (A_{\lambda,R}^{\zeta} \cap{\Theta} \cap B_{\lambda,R}^{\varrho})\right)
\cap \Phi_{\lambda,R}^{c_\Gamma}.
$$
\end{Prop}

\begin{proof}
Suppose by contradiction that there exist sequences $\lambda_n \to +\infty, R_n \to +\infty$,
and $$u_n \in \left((A_{\lambda_n,R_n}^{2\zeta} \cap B_{\lambda_n,R_n}^{2\varrho+1})
\setminus (A_{\lambda_n,R_n}^{\zeta} \cap{\Theta} \cap B_{\lambda_n,R_n}^{\varrho})\right)
\cap \Phi_{\lambda_n,R_n}^{c_\Gamma}$$
such that
$$
\big\|\Phi_{\lambda_n,R_n}'(u_n)\big\|_{\lambda_n,R_n}^* \to 0 \quad \text{as} \ n \to \infty.
$$
Since $u_n \in A_{\lambda_n,R_n}^{2\zeta}$, by Corollary \ref{C3.4}, we obtain $\{u_n\}$ and $\{\Phi_{\lambda_n,R_n}(u_n)\}$ are bounded. Passing to a subsequence, we may assume that
$$
\Phi_{\lambda_n,R_n}(u_n) \to c \leq c_\Gamma.
$$
Arguing as in Proposition \ref{P4.2} and Lemma \ref{L5.2}, there exists $u \in H_0^1(\Omega_\Gamma)$ such that
$\|u_n - u\|_{\lambda_n,R_n} \to 0$ as $n\to \infty$ and $\Phi_\Gamma'(u) = 0$.
Moreover, since $u_n \in \Theta_{2\kappa}$, we have
$$
\|u_n\|_{\lambda_n,\Omega_j'} > \frac{\rho\tau}{4},\quad j \in \Gamma.
$$
Hence, we obtain
$$
\left(\int_{\Omega_j} \big(|\nabla u|^2 + |u|^2\big) dx \right)^{1/2}\geq \frac{\rho\tau}{4} > 0,\quad j \in \Gamma,
$$
which implies that
$u|_{\Omega_j} \neq 0$ for $j \in \Gamma$.
Thus, $u \in \mathcal{M}_\Gamma$, and then
$\Phi_\Gamma(u) \geq c_\Gamma$.
On the other hand,
$$
\Phi_{\lambda_n,R_n}(u_n) \to \Phi_\Gamma(u)
\quad \text{and} \quad
\Phi_{\lambda_n,R_n}(u_n) \leq c_\Gamma.
$$
Hence, we obtain
$\Phi_\Gamma(u) = c_\Gamma$ which implies that $u \in \Upsilon_\Gamma$.
Since $u \in \Upsilon_\Gamma$, by the definitions of $\tau$ and $\varrho$, we have
$$
\left(\int_{\Omega_j} \bigl(|\nabla u|^2 + |u|^2\bigr)dx\right)^{1/2} > \tau,\quad j\in\Gamma,
$$
and
$$
\left(\int_{\Omega_\Gamma} \bigl(|\nabla u|^2 + (1+\vartheta)|u|^2\bigr)dx\right)^{1/2} < \varrho.
$$
Thus, by the strong convergence of $\{u_n\}$, we obtain
$u_n \in \Theta \cap B_{\lambda_n,R_n}^{\varrho}$
for large $n$. Furthermore,
$$
\|u_n\|_{\lambda_n,B_{R_n}(0)\setminus\Omega_\Gamma'}^2 \to 0
\quad \text{and} \quad
\big|\Phi_{\lambda_n,R_n}(u_n) - c_\Gamma\big| \to 0.
$$
Therefore,
$u_n \in A_{\lambda_n,R_n}^{\zeta} \cap{\Theta} \cap B_{\lambda_n,R_n}^{\varrho}$
for $n$ sufficiently large, which is a contradiction.
\end{proof}

\begin{Prop}\label{P6.2}
Let $\zeta \in (0,\zeta_*)$ and $\Lambda_*>0$, $R_*>0$ large enough given in Proposition $\ref{P6.1}.$ Then, for $\lambda \geq \Lambda_*$ and $R \geq R_*$, there exists a nontrivial solution $u_{\lambda,R}$ of problem \eqref{3.3} satisfying
$$
u_{\lambda,R} \in A_{\lambda,R}^{\zeta} \cap \Phi_{\lambda,R}^{c_\Gamma} \cap B_{\lambda,R}^{2\varrho+1}.
$$
\end{Prop}

\begin{proof}
Arguing by contradiction, suppose that $\Phi_{\lambda,R}$ has no critical point in
$A_{\lambda,R}^{\zeta} \cap \Phi_{\lambda,R}^{c_\Gamma} \cap B_{\lambda,R}^{2\varrho+1}$.
Since the Palais-Smale condition holds for $\Phi_{\lambda,R}$, there exists $d_{\lambda,R} > 0$ such that
$$
\big\|\Phi_{\lambda,R}'(u)\big\|_{\lambda,R}^* \geq d_{\lambda,R}, \quad u \in A_{\lambda,R}^{\zeta} \cap \Phi_{\lambda,R}^{c_\Gamma} \cap B_{\lambda,R}^{2\varrho+1}.
$$
Moreover, by Proposition \ref{P6.1}, we have
$$
\big\|\Phi_{\lambda,R}'(u)\big\|_{\lambda,R}^* \geq \sigma_0, \quad u \in \big(A_{\lambda,R}^{2\zeta} \setminus A_{\lambda,R}^{\zeta}\big) \cap \Phi_{\lambda,R}^{c_\Gamma},
$$
where $\sigma_0 > 0$ is independent of $\lambda$ and $R$.
Now, define $\Psi : E_{\lambda,R} \to [0,1]$ is a continuous function such that
$$
\begin{aligned}
&\Psi(u) = 1, \quad u \in A_{\lambda,R}^{3\zeta/2} \cap \Theta_\kappa \cap B_{\lambda,R}^{2\varrho}, \\
&\Psi(u) = 0, \quad u \notin A_{\lambda,R}^{2\zeta} \cap \Theta_{2\kappa} \cap B_{\lambda,R}^{2\varrho+1},\\
&0 \leq \Psi(u) \leq 1, \quad u \in E_{\lambda,R},
\end{aligned}
$$
and $Q : \Phi_{\lambda,R}^{c_\Gamma} \to E_{\lambda,R}$ is a function given by
$$
Q(u) =
\begin{cases}
-\Psi(u)\dfrac{Y(u)}{\|Y(u)\|_{\lambda,R}}, & u \in A_{\lambda,R}^{2\zeta} \cap B_{\lambda,R}^{2\varrho+1},\\[4pt]
0, & u \notin A_{\lambda,R}^{2\zeta} \cap B_{\lambda,R}^{2\varrho+1},
\end{cases}
$$
where $Y$ is a pseudo-gradient vector field for $\Phi_{\lambda,R}$ on
$\mathcal{K} = \big\{u \in E_{\lambda,R}: \Phi_{\lambda,R}'(u) \neq 0\big\}$.
Observe that $Q$ is well defined, since
$\Phi'_{\lambda,R}(u) \neq 0$ for $u \in A_{\lambda,R}^{2\zeta} \cap \Phi_{\lambda,R}^{c_\Gamma}.$
Moreover, we have
$$
\|Q(u)\|_{\lambda,R} \leq 1,\quad \forall \ \lambda \geq \Lambda_* \text{ and } u \in \Phi_{\lambda,R}^{c_\Gamma}.
$$
Consequently, the deformation flow
$\eta : [0,+\infty) \times \Phi_{\lambda,R}^{c_\Gamma} \to \Phi_{\lambda,R}^{c_\Gamma}$
defined by
$$
\begin{cases}
\dfrac{d\eta}{dt} = Q(\eta),\\
\eta(0,u) = u \in \Phi_{\lambda,R}^{c_\Gamma}
\end{cases}
$$
satisfies
\begin{equation}\label{6.1}
\frac{d}{dt}\Phi_{\lambda,R}\big(\eta(t,u)\big) \leq -\Psi\big(\eta(t,u)\big)\|\Phi'_{\lambda,R}\big(\eta(t,u)\big)\|^{*}_{\lambda,R} \leq 0,
\end{equation}
\begin{equation}\label{6.2}
\left\|\frac{d\eta}{dt}\right\|_{\lambda,R} =\left\|Q(\eta)\right\|_{\lambda,R}\leq 1,
\end{equation}
\begin{equation}\label{6.3}
\eta(t,u) = u,\quad \forall \ t \geq 0, \ u \in \Phi_{\lambda,R}^{c_\Gamma} \setminus \big(A_{\lambda,R}^{2\zeta} \cap B_{\lambda,R}^{2\varrho+1}\big).
\end{equation}
Now we consider two paths.\\
$(1)$~The path
$(t_1,\dots,t_l) \mapsto \eta\big(t,\gamma_0(t_1,\dots,t_l)\big)$, where $(t_1,\dots,t_l) \in [\rho,T]^l.$\\
Since $\zeta \in (0,\zeta_*)$, we have
$$
\gamma_0(t_1,\dots,t_l) \notin A_{\lambda,R}^{2\zeta},\quad \forall \ (t_1,\dots,t_l) \in \partial[\rho,T]^l
$$
and
$$
\Phi_{\lambda,R}\big(\gamma_0(t_1,\dots,t_l)\big) < c_\Gamma,\quad \forall \ (t_1,\dots,t_l) \in \partial[\rho,T]^l.
$$
Once $\gamma_0(t_1,\dots,t_l)\in \Theta_{2\kappa}$, for all $(t_1,\dots,t_l)\in [\rho,T]^l$, \eqref{6.3} gives that
$$
\eta\big(t,\gamma_0(t_1,\dots,t_l)\big)\big|_{\Omega_j'}\neq 0,\quad t\geq 0.
$$
Moreover, since $\zeta < \zeta_0$, condition $(b)$ holds.
Therefore,
$\eta\big(t,\gamma_0(t_1,\dots,t_l)\big) \in \Lambda$ for $t \geq 0.$\\
$(2)$~The path
$(t_1,\dots,t_l) \mapsto \gamma_0(t_1,\dots,t_l)$, where $(t_1,\dots,t_l) \in [\rho,T]^l.$\\
Since
$\operatorname{supp}\big(\gamma_0(t_1,\dots,t_l)\big) \subset \overline{\Omega_\Gamma}$,
we know that
$$
\Phi_{\lambda,R}\big(\gamma_0(t_1,\dots,t_l)\big) = \Phi_\Gamma\left(\sum_{j=1}^l t_j w_j\right) \leq c_\Gamma, \quad \forall \ (t_1,\dots,t_l)\in [\rho,T]^l.
$$
Moreover, by \eqref{5.26}, the above equality holds if and only if
$t_j = 1$ with $j = 1,\dots,l$.
Let
$$
\varepsilon_0 = \min\left\{\zeta,\frac{\sigma_0\kappa}{2},\frac{\sigma_0\varrho}{2},
\frac{\sigma_0}{2}\left(\sqrt{\frac{3\zeta}{2}}-\sqrt{\zeta}\right)\right\} > 0.
$$
we claim that
\begin{equation}\label{1130}
\max_{(t_1,\dots,t_l)\in[\rho,T]^l} \Phi_{\lambda,R}\big(\eta(T^*,\gamma_0(t_1,\dots,t_l))\big)
\le c_\Gamma - \varepsilon_0.
\end{equation}
In fact, writing
$u = \gamma_0(t_1,\dots,t_l)$ for $(t_1,\dots,t_l) \in [\rho,T]^l$,
if $u\notin A_{\lambda,R}^\zeta$,
then by \eqref{6.1}, we obtain
$$
\Phi_{\lambda,R}\big(\eta(T^*,u)\big) \leq \Phi_{\lambda,R}(u) \leq c_\Gamma - \zeta \leq c_\Gamma - \varepsilon_0.
$$
On the other hand, if $u\in A_{\lambda,R}^\zeta$, set
$$
\tilde{\eta}(t) = \eta(t,u), \quad \tilde{d}_{\lambda,R} = \min\{d_{\lambda,R},\sigma_0\},
\quad
T^* = \frac{2\varepsilon_0}{\tilde{d}_{\lambda,R}} > 0.
$$
Now we distinguish two cases.\\
$\textbf{Case 1}:$~Suppose that
$\tilde{\eta}(t) \in A_{\lambda,R}^{3\zeta/2} \cap \Theta_\kappa \cap B_{\lambda,R}^{2\varrho}$
for all $t\in [0,T^*]$.\\ Then
$\Psi\big(\tilde{\eta}(t)\big) = 1$
and
$$
\big\|\Phi_{\lambda,R}'\big(\tilde{\eta}(t)\big)\big\|_{\lambda,R} \ge \tilde{d}_{\lambda,R},\quad t\in [0,T^*].
$$
Thus, by \eqref{6.1}, we obtain
$$
\Phi_{\lambda,R}\big(\tilde{\eta}(T^*)\big)
= \Phi_{\lambda,R}(u) + \int_0^{T^*} \frac{d}{dt}\Phi_{\lambda,R}\big(\tilde{\eta}(t)\big)dt
\leq c_\Gamma - \frac{1}{2} \int_0^{T^*} \tilde{d}_{\lambda,R}dt 
\leq c_\Gamma - \frac{1}{2} \tilde{d}_{\lambda,R} T^* = c_\Gamma - \varepsilon_0.
$$
$\textbf{Case 2}:$~Suppose that there exists $t_0\in [0,T^*]$ such that
$\tilde{\eta}(t_0) \notin A_{\lambda,R}^{3\zeta/2} \cap \Theta_\kappa \cap B_{\lambda,R}^{2\varrho}$.\\
Let $t_2\in (0,T^*)$ be the first time at which $\tilde{\eta}(t)$ reaches the boundary of
$A_{\lambda,R}^{3\zeta/2} \cap \Theta_\kappa \cap B_{\lambda,R}^{2\varrho}$.
If
$$
\big|\Phi_{\lambda,R}\big(\tilde{\eta}(t_2)\big) - c_\Gamma\big| = \frac{3\zeta}{2},
$$
then by \eqref{6.1}, we obtain
$$
\Phi_{\lambda,R}\big(\tilde{\eta}(T^*)\big) \leq \Phi_{\lambda,R}\big(\tilde{\eta}(t_2)\big) = c_\Gamma - \frac{3\zeta}{2} \leq c_\Gamma - \varepsilon_0.
$$
Otherwise, let $t_1\in [0,t_2)$ be the last time such that
$$
\tilde{\eta}(t_1) \in A_{\lambda,R}^\zeta \cap \Theta \cap B_{\lambda,R}^\varrho.
$$
By the definitions of the above sets, we have the following situations.\\
$(i)$~$\tilde{\eta}(t_2)\in \partial\Theta_\kappa$. Since $\tilde{\eta}(t_1)\in\Theta$, we have
$$
\|\tilde{\eta}(t_2)-\tilde{\eta}(t_1)\|_{\lambda,R}\geq \kappa.
$$
$(ii)$~$\|\tilde{\eta}(t_2)\|_{\lambda,R}=2\varrho$. Since $\tilde{\eta}(t_1)\in B_{\lambda,R}^\varrho$, we have
$$
\|\tilde{\eta}(t_2)-\tilde{\eta}(t_1)\|_{\lambda,R}\geq \varrho.
$$
$(iii)$
$\displaystyle\|\tilde{\eta}(t_2)\|_{\lambda,B_R(0)\setminus\Omega_\Gamma'}^2 = \frac{3\zeta}{2}$.
Since
$\|\tilde{\eta}(t_1)\|_{\lambda,B_R(0)\setminus\Omega_\Gamma'}^2 \leq \zeta$,
we have
$$
\|\tilde{\eta}(t_2)-\tilde{\eta}(t_1)\|_{\lambda,R}
\geq \|\tilde{\eta}(t_2)\|_{\lambda,B_R(0)\setminus\Omega_\Gamma'} - \|\tilde{\eta}(t_1)\|_{\lambda,B_R(0)\setminus\Omega_\Gamma'} 
\geq \sqrt{\frac{3\zeta}{2}} - \sqrt{\zeta}.
$$
Consequently, by \eqref{6.2}, we obtain
$$
t_2 - t_1 \geq \|\tilde{\eta}(t_2)-\tilde{\eta}(t_1)\|_{\lambda,R} \geq \min\left\{\kappa,\varrho,\sqrt{\frac{3\zeta}{2}}-\sqrt{\zeta}\right\}.
$$
By the choice of $t_1$ and $t_2$, we have $\Psi\big(\eta(t,u)\big) = 1$
together with Proposition \ref{P6.1}, we obtain
$$
\big\|\Phi_{\lambda,R}'\big(\eta(t,u)\big)\big\|_{\lambda,R}^* \ge \sigma_0,\quad t\in (t_1,t_2).
$$
It follows from \eqref{6.1} that
$$
\Phi_{\lambda,R}\big(\eta(T^*,u)\big)
\leq \Phi_{\lambda,R}(u) - \int_{t_1}^{t_2}\sigma_0dt \leq c_\Gamma - \sigma_0(t_2-t_1) \leq c_\Gamma - \varepsilon_0.
$$
Therefore, \eqref{1130} is proved.\\
Fixing
$\tilde{\gamma}(t_1,\dots,t_l):=\eta\big(T^*,\gamma_0(t_1,\dots,t_l)\big)$
for all $(t_1,\dots,t_l)\in [\rho,T]^l$, we have $\tilde{\gamma}\in \Lambda$ and
$$
\tilde{\gamma}(t_1,\dots,t_l)\big|_{\Omega_j'}\not\equiv 0,\quad j\in \Gamma.
$$
By Lemma \ref{L5.5} and $\tilde{\gamma}(t_1,\dots,t_l)\big|_{\Omega_j'}\not\equiv 0$ for $j\in \Gamma$, there exists $(t_1,\dots,t_l)\in (\rho,T)^l$ such that
$$
\widetilde{\gamma}(t_1,\dots,t_l)\big|_{\Omega_\Gamma'}\in \mathcal{M}_\Gamma'.
$$
From the symmetry of the convolution kernel and \eqref{11291730}, we have
$$
\Phi_{\lambda,R}(u)\geq \Phi_{\lambda,\Gamma}\big(u\big|_{\Omega_\Gamma'}\big),\quad \forall \ u\in \widetilde{\gamma}\big([\rho,T]^l\big).
$$
Thus, we obtain
$$
c_{\lambda,\Gamma} \leq \Phi_{\lambda,\Gamma}\big(\tilde{\gamma}(t_1,\dots,t_l)\big|_{\Omega_\Gamma'}\big) \leq \Phi_{\lambda,R}\big(\tilde{\gamma}(t_1,\dots,t_l)\big) \leq c_\Gamma - \varepsilon_0,
$$
which contradicts Lemma \ref{L5.4}$(ii)$.
Therefore, we conclude that $\Phi_{\lambda,R}$ has a critical point
$u_{\lambda,R} \in A_{\lambda,R}^\zeta \cap \Phi_{\lambda,R}^{c_\Gamma} \cap B_{\lambda,R}^{2\varrho+1}$
for $\lambda\geq \Lambda_*$ and $R \geq R_*$ large enough.
\end{proof}

\section{Proof of Theorem \ref{T1.1}}
From Proposition \ref{P6.2}, for $\zeta \in (0,\zeta^*)$, there exist $\Lambda^* > 0$ and $R^* > 0$ such that problem \eqref{3.3} possesses a nontrivial solution $u_{\lambda,R}$ satisfying
$$
u_{\lambda,R} \in A_{\lambda,R}^\zeta \cap \Phi_{\lambda,R}^{c_\Gamma} \cap B_{\lambda,R}^{2\varrho+1}, \quad \forall\ \lambda \geq \Lambda^*, \ R \geq R^*.
$$
Now, we fix $\lambda \geq \Lambda^*$ and take a sequence $R_n \to +\infty$. Set $u_{\lambda,n} = u_{\lambda,R_n}$.
Since $\{u_{\lambda,n}\}$ is bounded in $H^1(\mathbb{R}^N)$, passing to a subsequence if necessary, there exists $u_\lambda \in H^1(\mathbb{R}^N)$ such that
$$
\Phi_{\lambda,R_n}(u_{\lambda,n}) \to d \leq c_\Gamma,
\quad
u_{\lambda,n} \rightharpoonup u_\lambda \text{ in } H^1(\mathbb{R}^N),
\quad
u_{\lambda,n} \to u_\lambda \text{ in } L^q_{\text{loc}}(\mathbb{R}^N), \ 2 \leq q < 2^*,
$$
and
$$
u_{\lambda,n}(x) \to u_\lambda(x) \ \text{ a.e. in } \mathbb{R}^N.
$$
By Lemma \ref{L4.4}, we have
$ 0\leq|u_{\lambda,n}(x)|\leq \alpha$ for $x \in \mathbb{R}^N \setminus \Omega_\Gamma'$. Hence, we also have
$$
0\leq |u_\lambda(x)| \leq \alpha, \quad x \in \mathbb{R}^N \setminus \Omega_\Gamma'.
$$

The next two lemmas play a fundamental role in the proof of Theorem \ref{T1.1}. Since their proofs follow from the similar arguments in the proof of Proposition \ref{P4.2}, we omit them.

\begin{Lem}\label{L7.1}
For each fixed $\eta > 0$, there exists $r > 0$ such that
$$
\limsup_{n\to\infty} \int_{\mathbb{R}^N \setminus B_r(0)} \big(|\nabla u_{\lambda,n}|^2 + \big(\lambda V(x)+1\big)|u_{\lambda,n}|^2\big) dx \leq \eta.
$$
\end{Lem}

\begin{Lem}\label{L7.2}
$u_{\lambda,n} \to u_\lambda$ in $H^1(\mathbb{R}^N)$.
Moreover,
$$
F_1(u_{\lambda,n}) \to F_1(u_\lambda) \ \text{ in } L^1(\mathbb{R}^N)
\quad \text{and} \quad
F_1'(u_{\lambda,n})u_{\lambda,n} \to F_1'(u_\lambda)u_\lambda \ \text{ in } L^1(\mathbb{R}^N).
$$
\end{Lem}
\noindent Now, define the functional $\Phi_\lambda : E_\lambda \to (-\infty,+\infty]$ by
$$
\begin{aligned}
\Phi_\lambda(u) &= \frac{1}{2} \int_{\mathbb{R}^N} \big(|\nabla u|^2 + (\lambda V(x)+1+\vartheta)|u|^2\big) dx + \vartheta\int_{\mathbb{R}^N} F_1(u) dx - \int_{\mathbb{R}^N} G_2(x,u) dx \\
&\quad - \frac{2_\mu^*}{8} \int_{\mathbb{R}^N} \left( \frac{1}{|x|^\mu} * G_1(x,|u|^2) \right) G_1(x,|u|^2) dx.
\end{aligned}
$$
By Lemma \ref{L7.1} and Lemma \ref{L7.2}, together with the Hardy-Littlewood-Sobolev inequality, passing to the limit in $\Phi_{\lambda,R_n}'(u_{\lambda,n}) = 0$,
we obtain $\Phi_\lambda'(u_\lambda) = 0$.
Furthermore, passing to the limit in the definition of $A_{\lambda,R_n}^\zeta$, we have
$$
\|u_\lambda\|_{\lambda,\mathbb{R}^N\setminus \Omega_\Gamma'}^2 \leq \zeta, \qquad |\Phi_\lambda(u_\lambda)-c_\Gamma| \leq \zeta.
$$
Since
$0 \leq | u_\lambda(x) |\leq \alpha$ in $\mathbb{R}^N \setminus \Omega_\Gamma',$
$u_\lambda$ is a nontrivial solution of problem \eqref{1.1}.
Finally, we are ready to complete the proof of Theorem \ref{T1.1}.\\

\noindent\textbf{Proof of Theorem \ref{T1.1}.}
Now, given $\zeta_n \in (0,\zeta^*)$ with $\zeta_n \to 0$ and $\lambda_n \to +\infty$.
From the above argument, there exists a nontrivial solution $u_{\lambda_n}$ of problem (1.1) satisfying
$$
\Phi_{\lambda_n}'(u_{\lambda_n}) = 0,\quad \|u_{\lambda_n}\|_{\lambda_n,\mathbb{R}^N\setminus \Omega_\Gamma} \to 0,\quad \Phi_{\lambda_n}(u_{\lambda_n}) \to b \leq c_\Gamma.
$$
Arguing as in Proposition \ref{P4.2} and Proposition \ref{P6.1}, passing to a subsequence if necessary, there exists $u \in H_0^1(\Omega_\Gamma)$ such that
$$
u_{\lambda_n} \to u \ \text{ in } H^1(\mathbb{R}^N)
\quad \text{and} \quad
u \equiv 0 \ \text{ in } \mathbb{R}^N \setminus \Omega_\Gamma.
$$
Moreover, $u$ is a nontrivial solution of
$$
\begin{cases}
\displaystyle -\Delta u + u = \left(\int_{\Omega_\Gamma} \frac{|u(y)|^{2_\mu^*}}{|x-y|^\mu} dy\right) |u|^{2_\mu^*-2}u + \vartheta u\log u^2, & x\in \Omega_\Gamma,\\
u = 0, & x\in \partial\Omega_\Gamma,
\end{cases}
$$
so
$\Phi_\Gamma(u) \geq c_\Gamma$.
On the other hand, we also know that $\Phi_{\lambda_n}(u_{\lambda_n}) \to \Phi_\Gamma(u)$.
Thus,
$\Phi_\Gamma(u) = b \geq c_\Gamma$.
Since $b\leq c_\Gamma$, we conclude that
$\Phi_\Gamma(u) = c_\Gamma$.
Hence, $u$ is a least energy solution of problem \eqref{1107}. This completes the proof of Theorem \ref{T1.1}.

\subsection*{Acknowledgements.}
The authors warmly thank the anonymous referee for her/his useful and nice comments on the paper.\\
	
\noindent
\textbf{Ethics Approval.}
There are no experiments or data related to ethical research in this article.\\
	
\noindent
\textbf{Funding.}
This work was supported by the Scientific Research Project for the Youth Scholars of Higher Education of Anhui Province under Grant No. 2025AHGXZK40611.\\
	
\noindent
\textbf{Conflict of Interest Statement.}  The authors declare that they have no conflict of interest.\\
	
\noindent
\textbf{Data Availability Statement.}  Data sharing is not applicable to this article as no new data were created or analyzed in this study.

\end{document}